\documentclass[twoside, 12pt]{article}
\usepackage{amsmath,amssymb,amsthm}
\usepackage[top=2cm, bottom=2cm, left=2cm, right=2cm]{geometry}
\usepackage{xcolor}
\usepackage{hyperref}

\hypersetup{
    colorlinks=true,
    linkcolor=blue,  
    citecolor=blue,  
    urlcolor=blue    
}
\newcommand{\flr}[1]{\left\lfloor #1 \right\rfloor}
\newcommand{\ceil}[1]{\left\lceil #1 \right\rceil}

\newtheorem{theorem}{Theorem}[section]
\newtheorem{lemma}[theorem]{Lemma}

\newtheorem{proposition}[theorem]{Proposition}
\newtheorem{claim}{Claim}

\usepackage{needspace}

\usepackage{bookmark}
\hypersetup{
  pdftitle={The logarithm of the multicolour Ramsey number R\_r(k) has order of magnitude rk log r},
  pdfauthor={Gang Yang, Yaping Mao},pdfsubject={05D10, 05C55}}
\newcommand{\A}{\mathcal A}
\newcommand{\floor}[1]{\flr{#1}}
\newcommand{\pairs}[1]{\binom{#1}{2}}

\newcommand{\by}[1]{#1}

\begin{document}
\title{\textbf{The logarithm of the multicolour Ramsey number \(R_r(k)\) has order of magnitude \(rk\log r\)}}

\author{
Gang Yang\footnote{Faculty of Environment and Information Sciences,
Yokohama National University, 79-2 Tokiwadai, Hodogaya-ku,
Yokohama 240-8501, Japan.
\texttt{yang-gang-zb@ynu.ac.jp}, \texttt{gangyang98@outlook.com}.}
\ and
Yaping Mao\footnote{Corresponding author.
Academy of Plateau Science and Sustainability and School of Mathematics
and Statistics, Qinghai Normal University, Xining, Qinghai 810008, China.
\texttt{yapingmao@outlook.com}.}
}
\date{}
\maketitle

\begin{abstract}
Let $R_r(k)$ denote the least integer $n$ such that every $r$-colouring
of the edges of the complete graph $K_n$ contains a monochromatic copy
of $K_k$. We prove that
$R_r(k)-1\ge r^{rk/80}$ for all integers $r\ge2$ and $k\ge3$. Together with the classical upper
bound of Erd\H{o}s and Szekeres, this implies that
$\log R_r(k)=\Theta(rk\log r)$ uniformly in $r$ and $k$.\\[2mm]
\textbf{Key words.} Ramsey numbers, edge colourings.\\[2mm]
\textbf{2020 Mathematics Subject Classification.} 05D10, 05C55.
\end{abstract}

\section{Introduction}

One of the most fundamental problems in Ramsey theory is to determine the
growth rate of the \textit{$r$-colour Ramsey number} $R_r(k)$, the minimum
$n\in\mathbb N$ such that every $r$-colouring of the edges of the complete
graph on $n$ vertices contains a monochromatic clique on $k$ vertices.
The finiteness of $R_r(k)$ follows from Ramsey's theorem~\cite{Ramsey1930}.
The classical argument of Erd\H{o}s and Szekeres~\cite{ES} gives
\[
 R_r(k)\le \frac{(r(k-1))!}{((k-1)!)^r}\le r^{r(k-1)}.
\]
In the other direction, Erd\H{o}s~\cite{Erdos47} showed in 1947 that a random
two-colouring gives an exponential lower bound on $R_2(k)$. By combining
this colouring with a simple product construction, Abbott~\cite{Abbott}
obtained a lower bound of the form $R_r(k)\ge c^{rk}$ for some absolute
constant $c>1$. Thus, for every $r\ge2$ and $k\ge3$, we have
$c^{rk}\le R_r(k)\le r^{rk}.$

Considerable progress has been made in recent years on both the upper
and lower bounds. For two colors, the classical upper bound of Erd\H{o}s and
Szekeres~\cite{ES} was successively sharpened by
Thomason~\cite{Thomason}, Conlon~\cite{Con} and Sah~\cite{Sah}.
Campos, Griffiths, Morris and Sahasrabudhe~\cite{CGMS}
obtained the first exponential improvement, proving that
\[
R_2(k)\le (4-\varepsilon)^k
\]
for some absolute constant $\varepsilon>0$ and all sufficiently
large $k$. For subsequent improvements to the exponential
base, see~\cite{GNNW,LW,KL,CFW}.

On the lower-bound side, Spencer~\cite{Sp75} used the
Lov\'asz local lemma to double the leading constant in the
classical lower bound of Erd\H{o}s~\cite{Erdos47}.
For every fixed $r\ge 3$, Conlon and Ferber~\cite{CF}
obtained an exponential improvement over the previously
known lower bounds. Further improvements were obtained by
Wigderson~\cite{Wig} and Sawin~\cite{Saw}, and subsequently
by Campos and Pohoata~\cite{CP} and, independently,
Attwa, L\'opez Vidal and Morris~\cite{ALM}.
More recently, Brada\v{c}~\cite[Theorem~1.6]{Bradac}
proved that
\[
R_r(k)=\Omega_r\left(2^{(r-1)k/2}\right)
\]
for every fixed $r\ge 3$.

The lower bound of Abbott has also been improved in a series of papers
by Conlon and Ferber~\cite{CF}, Wigderson~\cite{Wig}, Sawin~\cite{Saw},
and Campos and Pohoata~\cite{CP}. In particular,
Brada\v{c}~\cite[Theorem~1.6]{Bradac} recently proved that
 $R_r(k)=\Omega_r\big(2^{(r-1)k/2}\big)$
for every fixed $r\ge3$.

Despite these improvements, there remains a substantial gap between
the upper and lower bounds when the number of colours is allowed to
grow with $k$. For example, taking $r=k$, the classical bounds give
\[
 \Omega(k^2)\le \log R_k(k)\le O(k^2\log k).
\]
In this paper we close this gap by proving the following uniform lower
bound on $R_r(k)$.

\begin{theorem}\label{mainthm}
For every $r\ge2$ and $k\ge3$, we have
\[
 R_r(k)-1\ge r^{rk/80}.
\]
\end{theorem}

Together with the upper bound of Erd\H{o}s and Szekeres, Theorem~\ref{mainthm}
determines the order of magnitude of the logarithm of the multicolour
Ramsey number. More precisely, we have
\[
 \log R_r(k)=\Theta(rk\log r)
\]
uniformly in $r$ and $k$.

To explain the main idea behind our proof of Theorem~\ref{mainthm},
recall Abbott's product construction~\cite{Abbott}, in which the
vertices are words and the colour of an edge is determined by the
two letters at the first difference. A natural way to try to gain
the extra factor of $\log r$ is to reuse colours across coordinates.
The difficulty is that cliques of the same colour multiply.

Our main idea is to overcome this difficulty by allowing the colour
of an edge to depend also on the entries after the first difference.
We take as vertices rectangular arrays of letters and assign pairwise
disjoint sets of colours to the rows and columns. At the first
difference, we may use a colour belonging to either the row or the
column. By exploiting the entries that follow, we can reuse colours
while controlling the growth of monochromatic cliques.

We develop two constructions based on this idea. The first,
using successive deletions of colours, gives a logarithmic gain
when $r$ is large compared with $k$. The second, using induction
on the number of colours, allows us to obtain the desired gain
also for larger $k$. The following two propositions give the
bounds obtained from these constructions, respectively.

The following propositions give the bounds obtained from these two
constructions. Throughout the paper $\log$ denotes the logarithm to
base two and $\ln$ the natural logarithm.

\begin{proposition}\label{deletion}
Let $r\ge2$ and $k\ge3$. If $k<2^{16}$, then
\[
 \log(R_r(k)-1)\ge\frac{rk\log r}{80}.
\]
Moreover, if $k\ge2^{16}$, then
\[
 \log(R_r(k)-1)\ge\frac{rk\log(r/k)}{24}\qquad\text{if }\log(r/k)\ge12,
\]
and
\[
 \log(R_r(k)-1)\ge\frac{rk\log(r/k)}{20}\qquad\text{if }\log(r/k)\ge20.
\]
\end{proposition}

Note that the \emph{chromatic number} of a graph is the minimum
number of colours needed to colour its vertices so that adjacent
vertices receive different colours.

\begin{proposition}\label{array}
Let $r\ge2$ and $k\ge3$, and suppose that either
\[
\begin{array}{ll}
 \mathrm{(i)} &39.98\le \log r\le96
               \quad\text{and}\quad \log(r/k)\le\max\{12,0.30\log r\},\\[2mm]
 \mathrm{(ii)}&\log r\ge96
               \quad\text{and}\quad k\ge r^{3/4}.
\end{array}
\]
Then there exists an $r$-colouring of the edges of a complete graph
on at least $r^{rk/80}$ vertices containing no monochromatic copy
of $K_k$. Moreover, if $\log r\ge76$ and $k\ge r$, then we may choose
the colouring so that, for each colour, the graph formed by the edges
of that colour has chromatic number at most $2^{kr^{0.45}}$.
\end{proposition}

The remainder of this paper is organized as follows. In Section~\ref{sec:main}, we prove Theorem~\ref{mainthm} from
Propositions~\ref{deletion} and~\ref{array}. In Section~\ref{sec:props}, we prove
the two propositions, using successive deletions for the first and
induction on the number of colours for the second.
\section{Proof of Theorem~\ref*{mainthm}}\label{sec:main}

For $x\ge0$, let $[x]=\{1,\ldots,\floor{x}\}$. Write $\pairs{S}$ for
the set of two-element subsets of $S$ and $G[S]$ for the subgraph
of $G$ induced by $S$. 

For integers $k\ge3$ and $s,t\ge2$, Abbott~\cite[p.~9, (6)]{Abbott} proved
\begin{equation}\label{equa-1}
 R_{s+t}(k)-1\ge (R_s(k)-1)(R_t(k)-1).
\end{equation}
By the first-moment argument of Erd\H{o}s~\cite[p.~292, proof of
Theorem~I, (1)]{Erdos47}, the expected number of monochromatic
copies of $K_k$ in a uniformly random two-colouring of $K_n$ is
$\binom nk2^{1-\binom k2}$. Hence for integers $n\ge k\ge3$,
\begin{equation}\label{equa-2}
R_2(k)>n\quad \text{ if }\quad \binom nk<2^{\binom k2-1}.
\end{equation}

The following lemma serves two purposes. It gives an explicit
lower bound on $R_r(k)$, which we shall use to prove
Theorem~\ref{mainthm} for intermediate values of $r$, and
a probability estimate for arbitrary prescribed induced graphs,
which will be used in the proof of Lemma~\ref{layer}.
The proof adapts the rank argument and the empty-graph count in
Brada\v{c}~\cite[proofs of Lemmas~2.2 and~3.1]{Bradac}
to establish \eqref{eq:pattern} over $\mathbb F_2$.
The colouring used to derive \eqref{eq:P3} is the one
in~\cite[proof of Theorem~1.6]{Bradac}.

\begin{lemma}\label{lem:pattern}
Let $q\ge5$ and $N\ge1$ be integers, and let $b=q-1$.
For each $i\in[N]$, independently choose a pair of vectors
$(u_i,v_i)$ uniformly at random from
$\{(u,v)\in\mathbb F_2^b\times\mathbb F_2^b:
u\cdot v=1\}.$
Define a graph $G$ on the vertex set $[N]$ by joining
two vertices $i<j$ if and only if $u_i\cdot v_j=0$.

Then $G$ is $K_q$-free, and assigning the vector $u_i$
as the colour of vertex $i$ for each $i\in[N]$ gives
a proper vertex colouring of $G$.
Moreover, for every $q$-element subset $S$ of $[N]$
and every graph $F$ with vertex set $S$, we have
\begin{equation}\label{eq:pattern}
 \Pr(G[S]=F)\le 2^{-q^2/2+3q/2+2}
 \le 2^{-q^2/2+2q}.
\end{equation}
Consequently, for all integers $r\ge2$ and $k\ge3$,
\begin{equation}\label{eq:P3}
 \log(R_r(k)-1)\ge (r-1)(k/2-2).
\end{equation}
\end{lemma}

\begin{proof}
Suppose that $i_1<\cdots<i_t$ form a clique in $G$.
Let $U,V\in\mathbb F_2^{t\times b}$ be the matrices whose
$s$th rows are $u_{i_s}$ and $v_{i_s}$, respectively.
By construction, the matrix
\[
 M=UV^{\mathsf T}
   =(u_{i_s}\cdot v_{i_\ell})_{s,\ell\in[t]}
\]
is lower triangular with all diagonal entries equal to one.
Consequently,
$
 t=\operatorname{rank}(M)
 \le \operatorname{rank}(U)
 \le b=q-1,$
which shows that $G$ is $K_q$-free.
Moreover, if $i<j$ and $u_i=u_j$, then
$u_i\cdot v_j=u_j\cdot v_j=1$, and so $i$ and $j$ are
nonadjacent. Thus assigning the vector $u_i$
as the colour of vertex $i$ for each $i\in[N]$ gives
a proper vertex colouring of $G$.

To prove \eqref{eq:pattern}, relabel the vertices of $S$ in increasing
order as $1,\ldots,q$. Since we work over $\mathbb F_2$, the condition
$G[S]=F$ uniquely determines the value of $u_i\cdot v_j$ for every
$i<j$. We count the choices of $(u_1,v_1),\ldots,(u_q,v_q)$
that give rise to $F$ according to the rank sequence
\[
 h_0=0,\qquad
 h_j=\dim\langle u_1,\ldots,u_j\rangle
 \quad (1\le j\le q).
\]
Since $h_j-h_{j-1}\in\{0,1\}$ for every $j\in[q]$, there are
at most $2^q$ possible rank sequences.

Fix a rank sequence and suppose that $(u_i,v_i)$ has been
chosen for every $i<j$. Once $u_j$ is chosen, the prescribed
products $u_i\cdot v_j$ for $i<j$, together with
$u_j\cdot v_j=1$, give a linear system of rank $h_j$ in $v_j$.
Hence there are at most $2^{b-h_j}$ choices for $v_j$.
If $h_j=h_{j-1}$, then $u_j$ lies in the span of
$u_1,\ldots,u_{j-1}$, giving at most $2^b$ choices for
$(u_j,v_j)$. At the $\ell$th rank increase, $h_j=\ell$,
so there are at most $2^b2^{b-\ell}$ choices for $(u_j,v_j)$.
Multiplying these bounds over all $q$ steps, we see that
the number of choices corresponding to the fixed rank sequence
is at most
\[
 2^{bq}\prod_{\ell=1}^{h_q}2^{b-\ell}
 \le 2^{bq+\sum_{\ell=1}^{b}(b-\ell)}
 =2^{bq+\binom b2},
\]
where we used $h_q\le b$.
Summing over all possible rank sequences, we obtain at most
$2^{q+bq+\binom b2}$ choices giving rise to $F$.
On the other hand, for each vertex $i$, there are $2^b-1$
choices for a nonzero vector $u_i$, and for each such choice
there are exactly $2^{b-1}$ vectors $v_i$ satisfying
$u_i\cdot v_i=1$. By independence and uniformity, it follows that
\[
 \Pr(G[S]=F)
 \le \frac{2^{q+bq+\binom b2}}
 {((2^b-1)2^{b-1})^q}
 =\frac{2^{-q^2/2+3q/2+1}}{(1-2^{-b})^q},
\]
where the equality follows from $b=q-1$.
Since $q\ge5$, Bernoulli's inequality gives
\[
 (1-2^{-b})^q\ge 1-q2^{1-q}\ge \frac12.
\]
This proves \eqref{eq:pattern}.

For \eqref{eq:P3} we may assume $k\ge5$, as otherwise the right-hand
side is nonpositive. Let $a=(r-1)(k/2-2)$ and $N=\ceil{2^a}$.
Take $r-1$ independent copies $G_1,\ldots,G_{r-1}$ of $G$ with $q=k$.
By \eqref{eq:pattern} with $F$ the empty graph on $k$ vertices
and $N\le2^{a+1}$, the expected number of $k$-sets independent
in every $G_i$ is at most
\[
 \binom Nk 2^{-(r-1)(k^2/2-2k)}
 =\binom Nk 2^{-ak}\le\frac{2^k}{k!}<1.
\]
Fix a choice of $G_1,\ldots,G_{r-1}$ for which no $k$-set
is independent in every $G_i$. Colour each edge $\{x,y\}$ of $K_N$
by the least $i\in[r-1]$ for which $\{x,y\}\in E(G_i)$,
or by $r$ if $\{x,y\}\notin E(G_i)$ for every $i\in[r-1]$.
Each of the first $r-1$ colour classes is $K_k$-free,
and the vertex set of a $K_k$ in colour $r$ would be
independent in every $G_i$. Thus, $R_r(k)-1\ge N\ge2^a$.
\end{proof}
We now combine the preceding estimates with
Propositions~\ref{deletion} and~\ref{array} to prove
Theorem~\ref{mainthm}.
\begin{proof}[Proof of Theorem~\ref{mainthm}]
Let $n=2^{\ceil{k/2}}$. For $k=3,4$, we have $n=4$. Colour the edges of a
four-cycle in $K_4$ red and the two remaining edges blue.
This colouring contains no monochromatic $K_k$, and hence
$R_2(k)-1\ge 4=2^{\ceil{k/2}}$. For $k\ge5$, we have
$k!>2^{k+1}$ by induction, and hence
\[
 \binom nk\le\frac{2^{k\ceil{k/2}}}{k!}
 \le\frac{2^{\binom k2+k}}{k!}<2^{\binom k2-1}.
\]
Together with \eqref{equa-2}, this yields
\begin{equation}\label{eq:two-colours}
 R_2(k)-1\ge 2^{\ceil{k/2}}\qquad(k\ge3).
\end{equation}
Iterating \eqref{equa-1} and leaving one colour unused if $r$ is odd,
we obtain
\begin{equation}\label{eq:P1}
 \log(R_r(k)-1)\ge\floor{r/2}\log(R_2(k)-1)
 \ge\floor{r/2}\ceil{k/2}\ge\frac{rk}{6}.
\end{equation}

By Proposition~\ref{deletion}
we may assume $k\ge2^{16}$. If $\log r\le13$, the result follows from
\eqref{eq:P1} since $13/80<1/6$. If $13<\log r<39.98$, then
\eqref{eq:P3} gives
\[
 \frac{\log(R_r(k)-1)}{rk}
 \ge\left(1-\frac1r\right)\left(\frac12-\frac2k\right)
 \ge(1-2^{-13})\left(\frac12-2^{-15}\right)
 >\frac{39.98}{80}>\frac {\log r}{80}.
\]

Let $\log r\ge39.98$. By Proposition~\ref{array}, we may assume that
neither~(i) nor~(ii) holds. If $\log r\le96$, then
$\log(r/k)>\max\{12,0.3\log r\}$, and so Proposition~\ref{deletion} gives
\[
 \log(R_r(k)-1)\ge\frac{rk\log(r/k)}{24}
 >\frac{0.3rk\log r}{24}=\frac{rk\log r}{80}.
\]
For $\log r>96$ we have $k<r^{3/4}$, whence $\log(r/k)>(\log r)/4>24$.
Proposition~\ref{deletion} now gives
\[
 \log(R_r(k)-1)\ge\frac{rk\log(r/k)}{20}>\frac{rk\log r}{80}.\qedhere
\]
\end{proof}
\section{Proofs of Propositions~\ref*{deletion} and~\ref*{array}}\label{sec:props}

\subsection{Two auxiliary lemmas}\label{sec:tools}
We begin with two auxiliary lemmas that will be used in both
constructions.
\begin{lemma}\label{layer}
Let $q,m,J$ be integers with $q\ge 3$ and $1\le J\le m$, and let
$a>0$. Suppose that
\begin{equation}\label{eq:P2}
 m\left(1-\frac{4}{q}\right)
 \ge \frac{2a}{q}+J\log\frac{em}{J}.
\end{equation}
If $J=1$, the term $J\log(em/J)$ may be omitted.

Then there exist $m$ graphs $G_1,\ldots,G_m$, called \emph{layers},
on a common vertex set $V$ of size $\ceil{2^a}$ satisfying the
following two properties.
\begin{enumerate}
\item[(i)] Each $G_i$ is $K_q$-free and has chromatic number at most
$2^{q-1}$. If $q\ge 2^{16}$, then each $G_i$ has chromatic number
at most $2^{\floor{0.501q}}$.

\item[(ii)] For each pair of distinct vertices $x,y\in V$, let
\[
 I_{xy}=\{i\in[m]:\{x,y\}\in E(G_i)\}.
\]
Let $B$ be the graph on $V$ in which $x$ and $y$ are adjacent
if and only if $|I_{xy}|<J$. Then $B$ is $K_q$-free.
Equivalently, every $q$-element subset of $V$ contains two vertices
that are adjacent in at least $J$ layers.
\end{enumerate}
\end{lemma}

\begin{proof}
Since $a>0$, the hypothesis \eqref{eq:P2} implies $m(1-4/q)>0$, and so $q\ge 5$.
Let $N=\ceil{2^a}$ and $V=[N]$. If $N<q$, taking all $G_i$ to be
edgeless proves the lemma. We may therefore assume that $N\ge q$.
Apply the random construction in Lemma~\ref{lem:pattern}
independently $m$ times on the same vertex set $V$.
Denote the resulting random graphs by $H_1,\ldots,H_m$.
By Lemma~\ref{lem:pattern}, each $H_i$ is $K_q$-free
and has chromatic number at most $2^{q-1}$.

For $q<2^{16}$ set $G_i=H_i$. Otherwise put
$d=\floor{0.501q}$ and assign independent uniform labels
$\sigma_i(x)\in\{0,1\}^d$ to all $(i,x)\in[m]\times V$,
independently of the graphs $H_1,\ldots,H_m$.
Delete from each $H_i$ every edge whose endpoints have the
same label under $\sigma_i$. The resulting graph $G_i$ is
$K_q$-free and is properly coloured by $\sigma_i$.
Thus~(i) holds for every outcome.

In both cases, the graphs $G_1,\ldots,G_m$ are mutually independent,
since the random choices used to construct different layers are
independent.
We first show that for every $i\in[m]$, every $q$-element subset
$U$ of $V$ and every graph $F$ with vertex set $U$,
\begin{equation}\label{equ-23}
 \Pr(G_i[U]=F)\le 2^{-q^2/2+2q}.
\end{equation}
For $q<2^{16}$, this follows directly from \eqref{eq:pattern}.
Suppose that $q\ge 2^{16}$ and fix $i$, $U$ and $F$.
Let $\Pi$ be the random partition of $U$ induced by the binary
labels in layer $i$. Two vertices $x,y\in U$ lie in the same
class of $\Pi$ if and only if $\sigma_i(x)=\sigma_i(y)$.

Fix $t\in\{0,\ldots,q-1\}$. There are at most $q^{2t}$ partitions
of $U$ into $q-t$ classes. Indeed, given such a partition
$\mathcal P$, form an auxiliary forest on $U$ by joining the least
vertex of each class to every other vertex in that class.
The connected components of this forest are precisely the classes
of $\mathcal P$, and the forest has exactly
\[
 \sum_{C\in\mathcal P}(|C|-1)=q-(q-t)=t
\]
edges. Thus, the number of such partitions is at most
$\binom{\binom q2}{t}\le q^{2t}$.

Fix a partition $\mathcal P$ of $U$ into $q-t$ classes.
If $\Pi=\mathcal P$, then all vertices in each class of
$\mathcal P$ have the same binary label. Thus at most
$2^{d(q-t)}$ of the $2^{dq}$ equally likely labellings of $U$
induce $\mathcal P$, and hence
\[
 \Pr(\Pi=\mathcal P)
 \le \frac{2^{d(q-t)}}{2^{dq}}=2^{-dt}.
\]
On the event $\Pi=\mathcal P$, every edge of $H_i[U]$ between
distinct classes is retained, and every edge within a class is
deleted. Consequently, if $G_i[U]=F$, then $H_i[U]$ agrees with
$F$ on all pairs of vertices belonging to distinct classes.
The number of unordered pairs of vertices belonging to the
same class is
\[
 \sum_{C\in\mathcal P}\binom{|C|}{2}
 \le \frac q2\sum_{C\in\mathcal P}(|C|-1)
 =\frac{qt}{2}.
\]
It follows that at most $2^{qt/2}$ graphs $H_i[U]$ can yield $F$
under this deletion rule. Since $\Pi$ is independent of $H_i$,
the union bound and the first inequality in \eqref{eq:pattern} give
\[
 \Pr(\Pi=\mathcal P,\,G_i[U]=F)
 \le 2^{-dt}\,2^{qt/2}\,2^{-q^2/2+3q/2+2}.
\]
Summing over all partitions of $U$ gives
\[
 \Pr(G_i[U]=F)
 \le 2^{-q^2/2+3q/2+2}
 \sum_{t=0}^{q-1}\left(q^2\,2^{q/2-d}\right)^t.
\]
Note that the function $0.001x-2\log x-2$ is positive at $x=2^{16}$
and increasing for $x\ge 2^{16}$. Since $d\ge 0.501q-1$, we have
\[
 q^2\,2^{q/2-d}
 \le 2^{2\log q+1-0.001q}<\frac12.
\]
The geometric sum is therefore less than $2$, which gives
\[
 \Pr(G_i[U]=F)<2^{-q^2/2+3q/2+3}\le 2^{-q^2/2+2q}.
\]
This proves \eqref{equ-23}.

It remains to prove~(ii). Fix a $q$-element subset $U$ of $V$.
If $U$ spans a clique in $B$, then $|I_{xy}|<J$ for every
$\{x,y\}\in\binom U2$. Each $I_{xy}$ can therefore take at most
\[
 S=\sum_{j=0}^{J-1}\binom mj
\]
possible values. Since $0<J/m\le 1$, the binomial theorem gives
\[
 S\left(\frac Jm\right)^J
 \le \sum_{j=0}^{J-1}\binom mj\left(\frac Jm\right)^j
 \le \left(1+\frac Jm\right)^m
 \le e^J.
\]
Thus $\log S\le J\log(em/J)$. If $J=1$, we have $S=1$ and
$\log S=0$. In either case, the hypothesis gives
\[
 \frac{2a}{q}+\log S\le m\left(1-\frac4q\right).
\]

Each choice of the sets $I_{xy}$ for all $\{x,y\}\in\binom U2$
uniquely determines the graphs $G_1[U],\ldots,G_m[U]$, since
$\{x,y\}\in E(G_i[U])$ if and only if $i\in I_{xy}$.
Therefore, at most $S^{\binom q2}$ tuples of induced graphs can give
rise to a clique on $U$ in $B$. By independence of the layers
and \eqref{equ-23}, any prescribed tuple occurs with probability
at most $2^{-m(q^2/2-2q)}$. The union bound therefore gives
\[
 \Pr\bigl(U\text{ spans a clique in }B\bigr)
 \le S^{\binom q2}2^{-m(q^2/2-2q)}.
\]

Let $X$ count the $q$-element subsets of $V$ that span a clique
in $B$. By linearity of expectation and $N\le 2^{a+1}$,
\[
 \mathbb E[X]\le \frac{2^q}{q!}\,
 2^{\frac{q^2}{2}\left(\frac{2a}{q}+\log S-m(1-4/q)\right)}
 \le\frac{2^q}{q!}<1,
\]
where the last strict inequality holds because $q\ge 5$.
Thus $X=0$ with positive probability. Since~(i) holds for every
outcome, there is a choice of $G_1,\ldots,G_m$ satisfying
both~(i) and~(ii).
\end{proof}
We use the following form of the saturated-matrix argument
of Alon, Ben-Eliezer, Shangguan and Tamo~\cite[Appendix~A,
proof of Lemma~3.4(ii)]{ABST}.

\begin{lemma}\label{predict}
Let $X,t,h$ be integers with $X\ge2$, $t\ge1$ and $h\ge X$.
Let $\mathcal R$ be a finite nonempty set satisfying
\[
 h\ln|\mathcal R|<t\left(h\ln\frac{X}{X-1}-\ln X\right).
\]
Then there exists a function $f:\mathcal R\to[X]^t$ such that
$|E(\alpha)|<h$ for every $\alpha\in[X]^t$, where
\[
 E(\alpha)=\{U\in\mathcal R:f(U)_j\ne\alpha_j
 \text{ for every }j\in[t]\}.
\]
\end{lemma}
\begin{proof}
Choose the values of $f$ independently and uniformly in $[X]^t$.
For fixed $\alpha$ and $h$ distinct elements of $\mathcal R$,
the probability that all belong to $E(\alpha)$ is
$(1-1/X)^{ht}$. Hence
\[
 \Pr\bigl(\exists\alpha:\ |E(\alpha)|\ge h\bigr)
 \le X^t\binom{|\mathcal R|}{h}(1-1/X)^{ht}<1
\]
by the hypothesis.
\end{proof}

Let $J$ be a positive integer with $h\in\{J,J+1\}$.
Since $|E(\alpha)|\le J$, fix injections
$\rho_\alpha:E(\alpha)\to\{0,\ldots,J-1\}$. For $U\in E(\alpha)$
and $V\in E(\beta)$ put
\begin{equation}\label{eq:recovery}
 I_{\alpha,\beta}(U,V)
 =1+\big((\rho_\alpha(U)+\rho_\beta(V))\bmod J\big).
\end{equation}
By the injectivity of $\rho_\alpha$ and $\rho_\beta$,
the map $I_{\alpha,\beta}$ is injective in each variable
separately.

For the numerical estimates, reduce logarithms to $1\le x\le2$
by powers of two. With $v=(x-1)/(x+1)$, integration of the geometric
series gives
\begin{equation}\label{eq:log-estimate}
 0\le\ln x-2\sum_{j=0}^7\frac{v^{2j+1}}{2j+1}
 \le\frac{2v^{17}}{17(1-v^2)}<2\cdot10^{-9}.
\end{equation}
We bound positive rational powers of two and square roots by
raising rational bounds to the corresponding integer powers.
\subsection{Proof of Proposition~\ref{deletion}}\label{sec:delete}

We use the bounds $R_2(3)=6$, $R_2(4)=18$ and
$R_2(6)\ge102$~\cite[Table~Ia]{Rad}. For integers $N\ge2$ and $1\le J\le B$,
the Gilbert bound~\cite{Gilbert} gives a code in $[N]^B$ with
minimum Hamming distance at least $J$ and size at least
\begin{equation}\label{eq:gilbert}
 N^B\bigg/\sum_{j=0}^{J-1}\binom Bj(N-1)^j.
\end{equation}
For integers $q\ge2$ and $1\le p\le t$, Levenshtein's constant-weight
bound, as stated in~\cite[Eq.~(44)]{JV}, gives a family
$\mathcal F\subseteq\binom{[qt]}{t}$ such that
$|U\setminus V|\ge p$ for all distinct $U,V\in\mathcal F$
and
\begin{equation}\label{eq:constant-weight}
 |\mathcal F|\ge
 \frac{\binom{qt}{t}}
 {\displaystyle\sum_{j=0}^{p-1}
 \binom tj\binom{(q-1)t}j}.
\end{equation}
We are now ready to present our first construction.
\begin{proof}[Proof of Proposition~\ref{deletion}]
Let $r\ge2$ and $k\ge3$. Suppose first that $k<2^{16}$ and
$\log(r/k)<20$. If $\log r\le13$, then by \eqref{eq:P1},
\[
 \log(R_r(k)-1)\ge\frac{rk}{6}
 >\frac{13rk}{80}\ge\frac{rk\log r}{80}.
\]
We may therefore assume that $\log r>13$.
For $3\le k\le9$, the bounds on $R_2(3),R_2(4),R_2(6)$ and
monotonicity give $\log(R_2(k)-1)>2k/3$. Thus by \eqref{eq:P1},
\[
 \frac{\log(R_r(k)-1)}{rk}>
 \frac{1-2^{-13}}3>\frac{20+\log 9}{80}\ge\frac{\log r}{80}.
\]
For $10\le k<2^{16}$, the expression
\[
 (1-2^{-13})(1/2-2/k)-(20+\log k)/80
\]
is concave in $\log k$ and positive at both $k=10$ and
$k=2^{16}$. Since $\log r>13$ and $\log(r/k)<20$,
\eqref{eq:P3} gives
\[
 \frac{\log(R_r(k)-1)}{rk}
 >(1-2^{-13})\left(\frac12-\frac2k\right)
 >\frac{20+\log k}{80}>\frac{\log r}{80}.
\]

It remains to consider $k<2^{16}$ with $\log(r/k)\ge20$,
and $k\ge2^{16}$ with $\log(r/k)\ge12$.
Let $X$ be an integer with $X\ge5$ in the first case
and $X\ge2$ in the second. Set
\[
 s=\begin{cases}
 \ceil{k/4},&3\le k<32,\\
 \ceil{3k/8},&32\le k<2^{16},\\
 \ceil{0.499k},&k\ge2^{16}.
 \end{cases}
\]
We call each element $u=(u_1,\ldots,u_s)\in[X]^s$
a word of length $s$ over $[X]$, and call $u_j$
its $j$th letter.
For $u,v\in[X]^s$, write $u\prec_j v$ if $u$ and $v$ first
differ at coordinate $j$ and $u_j<v_j$.

\begin{claim}\label{clm:deletion-words}
There is a function $F:\pairs{[X]^s}\to[X]$ such that among any
$k$ distinct words in $[X]^s$ there are three distinct words
$u,v,v'$ and a coordinate $j\in[s]$ for which
\[
 u\prec_j v,\qquad u\prec_j v',\qquad
 F(\{u,v\})\ne F(\{u,v'\}).
\]
\end{claim}

\begin{proof}
For $3\le k\le12$, let $F(\{u,v\})=v_j$ whenever $u\prec_j v$.
Since $k>2^s$, among any $k$ distinct words there are three
that agree in their first $j-1$ coordinates and have pairwise
distinct $j$th coordinates for some $j\in[s]$. Otherwise, for
every $j$, each choice of the first $j-1$ coordinates would allow
at most two values of the $j$th coordinate, giving at most $2^s$
words. Ordering the three words so that $u_j<v_j<v'_j$ gives
$u\prec_j v$, $u\prec_j v'$ and
$F(\{u,v\})=v_j\ne v'_j=F(\{u,v'\})$.

For $k\ge13$, choose the values of $F$ independently and uniformly
from $[X]$. For each $k$-element set $S\subseteq[X]^s$, let $E_S$
be the event that $S$ contains no triple satisfying the claim.
Equivalently, $E_S$ occurs if and only if
\[
 \bigl|\{F(\{u,v\}):v\in S,\ u\prec_j v\}\bigr|\le1
 \qquad(u\in S,\ j\in[s]).
\]

To bound $\Pr(\bigcup_S E_S)$, order the elements of each $S$
lexicographically. For $0\le j\le s$, let $\mathcal P_j$ be the
partition of $[k]$ induced by agreement of the corresponding words
in their first $j$ coordinates. Each class is an interval, and
two consecutive indices belong to different classes of
$\mathcal P_j$ precisely when the corresponding words first
differ at or before coordinate $j$. The first differing coordinates
of the $k-1$ consecutive pairs therefore determine all the
partitions, giving at most $s^{k-1}$ possible sequences
$(\mathcal P_0,\ldots,\mathcal P_s)$.

For a fixed sequence of partitions, let $a_j=|\mathcal P_j|$,
so that $a_0=1$ and $a_s=k$. For $j\in[s]$, the $j$th coordinates
of the $k$ words can be chosen in at most $X^{a_j}$ ways, since
the $j$th coordinate is constant on each class of $\mathcal P_j$.
Thus the number of sets $S$ corresponding to
$(\mathcal P_0,\ldots,\mathcal P_s)$ is at most
$\prod_{j=1}^s X^{a_j}$.

The last word in each class of $\mathcal P_{j-1}$ has maximal
$j$th coordinate in that class. Consequently,
\[
 \bigl|\{u\in S:u\prec_j v\text{ for some }v\in S\}\bigr|
 \le k-a_{j-1}.
\]
On $E_S$, for each such $u$ all values $F(\{u,v\})$ with
$u\prec_j v$ coincide. Since each pair has a unique first
differing coordinate, at most $\prod_{j=1}^s X^{k-a_{j-1}}$
assignments of $F$ to $\pairs{S}$ satisfy $E_S$. Each assignment
has probability $X^{-\binom k2}$. Summing over the sequences of
partitions and using $\sum_{j=1}^s(a_j-a_{j-1})=k-1$ gives
\[
 \Pr\left(\bigcup_S E_S\right)
 \le\sum_S\Pr(E_S)
 \le s^{k-1}X^{sk+k-1-\binom k2}
 =\frac{1}{Xs}\left(sX^{s+1-(k-1)/2}\right)^k.
\]
For $13\le k<2^{16}$, the definition of $s$ and $X\ge5$ give
\[
 s+1+\log_X s\le
 \begin{cases}
 \dfrac{k+3}{4}+1+\log_5\dfrac{k+3}{4},&13\le k<32,\\[5pt]
 \dfrac{3k+7}{8}+1+\log_5\dfrac{3k+7}{8},&32\le k<2^{16}.
 \end{cases}
\]
At the respective left endpoints, the upper bounds satisfy
$5+\log_5 4<6$ and $111/8+\log_5(103/8)<31/2$.
Both have derivative at most $(3/8)(1+1/(4\ln5))<1/2$,
so $s+1+\log_X s<(k-1)/2$ throughout both intervals.
For $k\ge2^{16}$, since $X\ge2$ and $(\log k)/k$ is decreasing,
\[
 s+1+\log_X s\le0.499k+2+\log k
 \le0.499k+2+k/4096<(k-1)/2.
\]
Thus $\Pr(\bigcup_S E_S)\le1/(Xs)<1$, proving the claim.
\end{proof}

Fix $F$ as in Claim~\ref{clm:deletion-words}.
Let $H,A,n_1,\ldots,n_H$ be positive integers, and for
each $i\in[H]$, let $a_{i1},\ldots,a_{in_i}$ be positive
integers satisfying
\[
 \sum_{h=1}^{n_i}a_{ih}=A.
\]
The vertex set consists of all $H\times s$ arrays
$x=(x_{ij})$ such that
\[
 x_{ij}=(x_{ij1},\ldots,x_{ijn_i})
 \in\prod_{h=1}^{n_i}[2^{a_{ih}}]
 \qquad (i\in[H],\ j\in[s]).
\]
We call $x_{ijh}\in[2^{a_{ih}}]$ the letter of $x$ at position
$(i,j,h)$. Each entry $x_{ij}$ has $\prod_{h=1}^{n_i}2^{a_{ih}}=2^A$
possible values, so there are $2^{HsA}$ vertices.

Distinct arrays $x,y$ split at the lexicographically first
triple $(i,j,h)$ for which $x_{ijh}\ne y_{ijh}$.

For each $i<H$, let $n_i=X-1$ and let $p_i,t_i$ be integers
with $1\le p_i\le t_i$. Assign to row $i$ an ordered list
of $Xt_i$ distinct colours. No colours are assigned to row $H$.

For $i<H$ and $h\in[X-1]$, put $q=X-h+1$ and suppose that
$D_{ih}:[2^{a_{ih}}]\to\binom{[qt_i]}{t_i}$ satisfies
\begin{equation}\label{eq:S1}
 |D_{ih}(u)\setminus D_{ih}(v)|
 =|D_{ih}(v)\setminus D_{ih}(u)|\ge p_i
 \qquad(u\ne v).
\end{equation}
For each $i<H$, each vertex $x$ and each column $j$, start
with a copy of the list assigned to row $i$. In each round
$h=1,\ldots,X-1$, number the remaining colours from $1$ to
$(X-h+1)t_i$ in their original relative order and delete those
with indices in $D_{ih}(x_{ijh})$.
For each colour $c$ assigned to row $i$, define $W_c(x)\in[X]^s$ by
\[
 W_c(x)_j=
 \begin{cases}
 h,&\text{if $c$ is deleted in round $h$ in column $j$},\\
 X,&\text{if $c$ survives all rounds in column $j$}.
 \end{cases}
\]

Let $M\ge1$ and $N\ge0$ be integers.
Assign to each column $j$ the $M$ colours $(j,g)$, $g\in[M]$,
and $N$ further colours, each reserved for a single position
$(i,j,h)$ in that column. The sets of colours assigned to the
rows and columns are pairwise disjoint.
For each $i\in[H]$, choose pairwise disjoint sets
$S_{i1},\ldots,S_{in_i}\subseteq[M]$. The set $S_{ih}$ specifies
the indices available at $(i,j,h)$ for every $j\in[s]$.
Sets belonging to different rows may intersect.

Let $d,J_1,\ldots,J_H$ be positive integers.
At each position $(i,j,h)$, assign to every unordered pair
of distinct letters $\{u,v\}\in\binom{[2^{a_{ih}}]}{2}$
either a colour reserved for $(i,j,h)$ or an ordered list
of $J_i$ distinct elements of $S_{ih}$.
The assignment depends only on $(i,j,h)$ and $\{u,v\}$.

For each colour $c$ reserved for $(i,j,h)$, require the graph
on $[2^{a_{ih}}]$ with edge set
\[
 \left\{\{u,v\}\in\binom{[2^{a_{ih}}]}{2}:
 \{u,v\}\text{ is assigned }c\text{ at }(i,j,h)\right\}
\]
to be $K_k$-free.
For each $g\in S_{ih}$, let $G_{ijh}(g)$ be the graph on
$[2^{a_{ih}}]$ in which two distinct letters $u,v$ are adjacent
if and only if $\{u,v\}$ is assigned a list containing $g$
at $(i,j,h)$. Require $G_{ijh}(g)$ to be $K_k$-free and to
admit a proper vertex colouring
\[
 \varphi_{ijh,g}:[2^{a_{ih}}]\longrightarrow\{0,1\}^d.
\]
Fix one such colouring for each $i,j,h$ and $g\in S_{ih}$.

For each $i<H$, assume $J_i+1\ge X$ and
\begin{equation}\label{eq:S2}
 d(H-i)J_i(J_i+1)\ln2
 <p_i\big[(J_i+1)\ln(X/(X-1))-\ln X\big].
\end{equation}
Applying Lemma~\ref{predict} with
$\mathcal R=\{0,1\}^{d(H-i)J_i}$, $t=p_i$ and $h=J_i+1$ gives
a map $f:\mathcal R\to[X]^{p_i}$ such that, for each
$\alpha\in[X]^{p_i}$, the set
\[
 E(\alpha)=\{U\in\mathcal R:f(U)_a\ne\alpha_a
                    \text{ for every }a\in[p_i]\}
\]
has at most $J_i$ elements. Fix an injection
$\rho_\alpha:E(\alpha)\to\{0,\ldots,J_i-1\}$ for each $\alpha$.
Use the same $f$ and $\rho_\alpha$ throughout row $i$, with
$J=J_i$ in \eqref{eq:recovery}.

Let $xy$ be an edge of the complete graph on the arrays,
and suppose that $x$ and $y$ split at $(i,j,h)$.
Order the endpoints so that $x_{ijh}<y_{ijh}$.
If $\{x_{ijh},y_{ijh}\}$ is assigned a colour $c$ reserved
for $(i,j,h)$, give $xy$ colour $c$.
Otherwise, let $(g_1,\ldots,g_{J_i})$ be the ordered list
assigned to $\{x_{ijh},y_{ijh}\}$ at $(i,j,h)$.
In this case, if $i=H$, give $xy$ colour $(j,g_1)$.

Suppose that $i<H$ and that $\{x_{ijh},y_{ijh}\}$ is assigned
the list $(g_1,\ldots,g_{J_i})$.
Since $x_{ijh'}=y_{ijh'}$ for $h'<h$, the lists of colours
remaining at $x$ and $y$ in row $i$, column $j$, coincide at
the start of round $h$. For either ordering $(z,w)$ of $x,y$,
the colours deleted at $z$ but not at $w$ in round $h$ occupy
the positions in
\[
 D_{ih}(z_{ijh})\setminus D_{ih}(w_{ijh})
\]
in this common list. By \eqref{eq:S1} there are at least $p_i$
such colours. In the order fixed for row $i$, let
$c_1(z),\ldots,c_{p_i}(z)$ be the first $p_i$ colours satisfying
\[
 W_c(z)_j=h<W_c(w)_j.
\]
As $z_{ij'}=w_{ij'}$ for $j'<j$, we have
$W_{c_a(z)}(z)\prec_j W_{c_a(z)}(w)$ for every $a\in[p_i]$.
Define $\alpha_z\in[X]^{p_i}$ by
\[
 (\alpha_z)_a=F\bigl(\{W_{c_a(z)}(z),W_{c_a(z)}(w)\}\bigr)
 \qquad(a\in[p_i]).
\]
Both $c_a(z)$ and $\alpha_z$ depend on the edge $xy$ as well
as on the endpoint $z$.

For each endpoint $z\in\{x,y\}$, form a binary vector
$U_{xy}(z)\in\{0,1\}^{d(H-i)J_i}$ by concatenating
$J_i(H-i)$ vectors of length $d$. Each of these vectors
occupies $d$ consecutive coordinates of $U_{xy}(z)$ and is
called a block. Index the blocks by
$(\ell,i')\in[J_i]\times\{i+1,\ldots,H\}$ in increasing order
of $\ell$ and, for each $\ell$, in increasing order of $i'$.
The $(\ell,i')$-block is
\[
 \bigl(U_{xy}(z)\bigr)_{\ell,i'}=
 \begin{cases}
 \varphi_{i'jh',g_\ell}(z_{i'jh'}),
   &\text{if }g_\ell\in S_{i'h'}\text{ for some }h'\in[n_{i'}],\\
 0^d,&\text{otherwise}.
 \end{cases}
\]
Here $h'$ is unique whenever it exists, since the sets
$S_{i'1},\ldots,S_{i'n_{i'}}$ are pairwise disjoint, and $0^d$
denotes the vector of $d$ zeros.

Write $U=U_{xy}(x)$, $V=U_{xy}(y)$, $\alpha=\alpha_x$ and
$\beta=\alpha_y$. Give $xy$ the colour
\[
 \begin{cases}
 c_a(x), & U\notin E(\alpha),\quad
        a=\min\{b\in[p_i]:f(U)_b=\alpha_b\},\\
 c_a(y), & U\in E(\alpha),\ V\notin E(\beta),\quad
        a=\min\{b\in[p_i]:f(V)_b=\beta_b\},\\
 (j,g_\ell),& U\in E(\alpha),\ V\in E(\beta),\quad
        \ell=I_{\alpha,\beta}(U,V).
 \end{cases}
\]

For a colour $c$ reserved for $(i,j,h)$, every edge of colour
$c$ splits at $(i,j,h)$. A clique of colour $c$ therefore has
pairwise distinct letters at $(i,j,h)$, and every two of these
letters form an edge of the $K_k$-free graph defined by $c$
at $(i,j,h)$. Thus the clique has fewer than $k$ vertices.

Suppose that a $K_k$ has colour $c$ assigned to row $i$.
Every edge $xy$ of this clique splits in row $i$. If it splits
at $(i,j,h)$, then $W_c(x)$ and $W_c(y)$ first differ at $j$,
and
\[
 \min\{W_c(x)_j,W_c(y)_j\}=h,
\]
since exactly one endpoint deletes $c$ in round $h$ of column $j$.
In particular, the $k$ words $W_c(x)$ are distinct.
By Claim~\ref{clm:deletion-words}, there are vertices $x,y,z$
and $j\in[s]$ such that, for $u=W_c(x)$,
\[
 u\prec_j W_c(y),\qquad u\prec_j W_c(z),\qquad
 F(\{u,W_c(y)\})\ne F(\{u,W_c(z)\}).
\]
It follows that $xy$ and $xz$ both split at $(i,j,h)$,
where $h=u_j$, and
\[
 W_c(x)_j=h<\min\{W_c(y)_j,W_c(z)_j\}.
\]
If $y_{ijh}\ne z_{ijh}$, then $yz$ also splits at $(i,j,h)$,
since $y$ and $z$ agree with $x$ at all earlier positions.
Neither $y$ nor $z$ deletes $c$ in round $h$ of column $j$,
so $yz$ cannot have colour $c$. Thus $y_{ijh}=z_{ijh}$.

The unordered pairs $\{x_{ijh},y_{ijh}\}$ and
$\{x_{ijh},z_{ijh}\}$ are equal and hence have the same ordered
list of indices at $(i,j,h)$. Each block at $x$ is determined
by this list, the split position and $x$ itself. Consequently,
$U_{xy}(x)=U_{xz}(x)$. Since $y_{ijh}=z_{ijh}$, the first
$p_i$ colours selected at $x$ are also the same
on both edges. Since $x$ is the endpoint that deletes $c$ in
round $h$ on both edges, $c$ occurs at the same index $a$ in
these two lists. The colouring rule at $x$, irrespective of the
ordering of the endpoints, gives
\[
 F(\{u,W_c(y)\})=f(U_{xy}(x))_a
 =f(U_{xz}(x))_a=F(\{u,W_c(z)\}),
\]
contrary to the choice of $x,y,z$.

Consider a clique of colour $(j,g)$ with at least two vertices.
Let $i$ be the first row in which the vertices do not all agree,
and partition the clique according to equality of their $i$th
rows. Every edge between distinct parts splits in row $i$.
Since its colour is $(j,g)$, it splits in column $j$ at an
index $h$ with $g\in S_{ih}$. The disjointness of
$S_{i1},\ldots,S_{in_i}$ makes $h$ the same for all such edges.
The letter at $(i,j,h)$ is constant on each part, and the
letters of distinct parts are distinct and adjacent in
$G_{ijh}(g)$. Thus there are fewer than $k$ parts.

If $i=H$, each part is a singleton. Suppose that $i<H$.
Fix a part and a vertex $y$ outside it. As $x$ ranges over
this part, the $i$th rows of $x$ and $y$ are fixed. Thus, the
list $(g_1,\ldots,g_{J_i})$ assigned to $\{x_{ijh},y_{ijh}\}$,
the index $\ell$ with $g_\ell=g$, and the vectors $\alpha_x$
and $\alpha_y$ are fixed. Each block of $U_{xy}(y)$ is also
fixed, since $y$ and the list of indices are fixed.

The edge $xy$ has colour $(j,g)$, so $U_{xy}(x)\in E(\alpha_x)$
and $U_{xy}(y)\in E(\alpha_y)$. By \eqref{eq:recovery}, in
either ordering of the endpoints,
\[
 \rho_{\alpha_x}(U_{xy}(x))
 \equiv \ell-1-\rho_{\alpha_y}(U_{xy}(y))\pmod{J_i}.
\]
The right-hand side is independent of $x$. Since $\rho_{\alpha_x}$
is injective with values in $\{0,\ldots,J_i-1\}$, the vector
$U_{xy}(x)$ is constant as $x$ ranges over the part.

If the part contained distinct vertices $x,x'$, then $xx'$
would split at some $(i',j,h')$ with $i'>i$, since $xx'$ has
colour $(j,g)$. In particular, $g=g_\ell\in S_{i'h'}$ and
\[
 \{x_{i'jh'},x'_{i'jh'}\}\in E(G_{i'jh'}(g)).
\]
The proper colouring $\varphi_{i'jh',g}$ therefore gives
\[
 \bigl(U_{xy}(x)\bigr)_{\ell,i'}
 =\varphi_{i'jh',g}(x_{i'jh'})
 \ne\varphi_{i'jh',g}(x'_{i'jh'})
 =\bigl(U_{x'y}(x')\bigr)_{\ell,i'},
\]
contradicting $U_{xy}(x)=U_{x'y}(x')$.
Thus every part is a singleton and the clique has fewer than
$k$ vertices.

The colouring has no monochromatic $K_k$. The rows contribute
$X\sum_{i<H}t_i$ colours and the columns contribute $s(M+N)$.
Thus, if
\[
 X\sum_{i<H}t_i+s(M+N)\le r,
\]
then $R_r(k)-1\ge 2^{HsA}$, and hence
\begin{equation}\label{eq:S3}
 \log(R_r(k)-1)\ge HsA.
\end{equation}

To obtain the maps $D_{ih}$ in \eqref{eq:S1}, fix $i<H$,
write $t=t_i$, $p=p_i$ and assume $Xt\le r$.
For $2\le q\le X$, let $\mathcal F_q\subseteq\binom{[qt]}t$
have maximum size subject to $|U\setminus V|\ge p$ for distinct
$U,V\in\mathcal F_q$. By \eqref{eq:constant-weight},
\[
 |\mathcal F_q|
 \ge \frac{\bigl(q^q/(q-1)^{q-1}\bigr)^t}
 {(qt+1)(q-1)^p(et/p)^{2p}},
\]
since $t$ is a mode of $\mathrm{Bin}(qt,1/q)$ and
$\sum_{j=0}^{p-1}\binom nj\le(en/p)^p$ for $n\ge p$.
Taking logarithms and summing over $q$ yields
\begin{equation}\label{eq:S4}
 \sum_{q=2}^X\log|\mathcal F_q|\ge
 tX\log X-X\log(r+1)-p\log((X-1)!)-2(X-1)p\log(et/p).
\end{equation}
Two disjoint $t$-sets give $|\mathcal F_q|\ge2$. If $A\ge X-1$
and the right side of \eqref{eq:S4} is at least $A+X$, then
$\sum_{q=2}^X\floor{\log|\mathcal F_q|}\ge A$. Thus there exist
integers
\[
 1\le a_{ih}\le\floor{\log|\mathcal F_{X-h+1}|},
 \qquad \sum_{h=1}^{X-1}a_{ih}=A.
\]
Any injection $D_{ih}:[2^{a_{ih}}]\to\mathcal F_{X-h+1}$
then satisfies \eqref{eq:S1}.

For $k<2^{16}$ and $\log(r/k)\ge20$, let
\[
 \begin{gathered}
 H=\floor{0.4\log(r/k)},\qquad X=\floor{(r/k)^{1/4}/6},
 \qquad A=\ceil{\frac{rk\log r}{80Hs}},\\
 t=\floor{0.8r/(HX)},\qquad p=\floor{t/22},\qquad
 J=\ceil{2X\ln X},\qquad d=\ceil{k/2}.
 \end{gathered}
\]
Take $t_i=t$, $p_i=p$ for $i<H$ and $n_i=X-1$, $J_i=J$,
$a_{ih}=a_h$ for all $i\in[H]$.
We have $H\ge8$, $X\ge5$ and, by $\ln x\le x/e$ applied to
$(r/k)^{1/16}$ and $\sqrt X$,
\[
 H\le3.4(r/k)^{1/16},\qquad \ln X\le0.31(r/k)^{1/8}.
\]
Thus, $r/(HX)\ge(18/3.4)(r/k)^{11/16}>70000$, and so
$t\ge0.79r/(HX)$ and $p\ge0.045t$.

Since $Xt\le r$, $p\le t/22$ and $p\log(et/p)$ is increasing
for $p\le t$, the right side of \eqref{eq:S4} is at least
\[
 tX\left[\frac{21}{22}\log X-\frac1{11}\log(22e)\right]-X\log(r+1).
\]
For $X\ge5$, the first inequality below follows by comparison
at $X=5$ and the fact that $21/22>0.32$. Since $6(X+1)>(r/k)^{1/4}$,
\[
 \frac{21}{22}\log X-\frac1{11}\log(22e)
 >0.32\log(7.2X)\ge0.32\log(6(X+1))>0.08\log(r/k).
\]
Moreover, $\log(r+1)+2<2.5(H+1)+19<6H$ and
\[
 \frac{k\log r}{80s}\le
 \max\left\{\frac{\log(r/k)+5}{20},\frac{\log(r/k)+16}{30}\right\}
 \le\frac{\log(r/k)}{16}.
\]
Since $6HX<0.0001r$ and $\log(r/k)\ge2.5H$, the right side
of \eqref{eq:S4} exceeds
\[
 0.0632\,\frac{r\log(r/k)}H-0.0001r+2X
 >\frac{r\log(r/k)}{16H}+2X\ge A+X.
\]
Also $s\le0.4k$ gives $A\ge r/12.8>X$, so the $a_h$ exist.

Since $J\ge2X\ln X$ and $X\le(r/k)^{1/4}/6$, we have
\[
 (J+1)\ln\frac X{X-1}-\ln X\ge\frac{J+1}{2X},\qquad
 \frac{t}{kHX^2\ln X}\ge\frac{0.79\cdot6^3}{3.4^2\cdot0.31}>47.
\]
Since $d\le2k/3$, $J\le(17/8)X\ln X$ and
$0.045\cdot47>(17/6)\ln2$, we have $p\ge0.045t>2XdHJ\ln2$.
Thus $J+1\ge X$ and \eqref{eq:S2} holds for all $i<H$.

For $m_h=\ceil{1.05a_h/d}+128J$, the Gilbert bound
\eqref{eq:gilbert} gives a code
$\mathcal C_h\subseteq(\{0,1\}^d)^{m_h}$ of minimum Hamming
distance at least $J$ with
\[
 \log|\mathcal C_h|\ge
 \frac{m_h}{128}\bigl(127d-\log(128e)\bigr)\ge a_h,
\]
since $J\le m_h/128$, $\sum_{j<J}\binom{m_h}j\le(128e)^{m_h/128}$
and $d\ge2$.

Since $|\mathcal C_h|\ge 2^{a_h}$, for each $h\in[X-1]$
we may associate with every $u\in[2^{a_h}]$ a distinct
element
\[
 (u_1,\ldots,u_{m_h})\in\mathcal C_h,
 \qquad u_a\in\{0,1\}^d\quad(a\in[m_h]).
\]
By the minimum Hamming distance of $\mathcal C_h$,
\[
 \bigl|\{a\in[m_h]:u_a\ne v_a\}\bigr|\ge J
 \qquad(u,v\in[2^{a_h}],\ u\ne v).
\]

Since $d=\ceil{k/2}$, \eqref{eq:two-colours} gives
$R_2(k)>2^d$. Thus, there exists a two-colouring
\[
 \chi:\binom{\{0,1\}^d}{2}\to[2]
\]
with no monochromatic $K_k$.

Take $N=0$ and $M=2\sum_{h=1}^{X-1}m_h$. Identify $[M]$ with
the set of triples $(h,a,\gamma)$ with $h\in[X-1]$,
$a\in[m_h]$ and $\gamma\in[2]$. For every $i\in[H]$, let
\[
 S_{ih}=\{(h,a,\gamma):a\in[m_h],\ \gamma\in[2]\}.
\]
For each $\{u,v\}\in\binom{[2^{a_h}]}{2}$, let
$b_1<\cdots<b_J$ be the $J$ smallest elements of
\[
 \{a\in[m_h]:u_a\ne v_a\}.
\]
At each position $(i,j,h)$, assign to $\{u,v\}$ the
ordered list $(g_1,\ldots,g_J)$ defined by
\[
 g_\ell=(h,b_\ell,\chi(\{u_{b_\ell},v_{b_\ell}\}))
 \qquad(\ell\in[J]).
\]

For $g=(h,a,\gamma)\in S_{ih}$, every edge $\{u,v\}$ of
$G_{ijh}(g)$ satisfies $u_a\ne v_a$ and
$\chi(\{u_a,v_a\})=\gamma$. Thus $\varphi_{ijh,g}(u)=u_a$
is a proper vertex colouring and maps each clique injectively
to a clique of colour $\gamma$ under $\chi$. Thus $G_{ijh}(g)$
is $K_k$-free.

Using $M\le2.1A/d+2(X-1)(128J+1)$, $s\le0.4k$,
$J\le(17/8)X\ln X$ and $\log r<2.5H+18.5$, we obtain
\[
 \begin{aligned}
 \frac{X(H-1)t+sM}{r}
 \le 0.8(1-1/H)+\frac{4.2\log r}{80H}
      +\frac{220kX^2\ln X}{r}\le 0.96+\frac{220\cdot0.31}{36}(k/r)^{3/8}<1.
 \end{aligned}
\]
By \eqref{eq:S3}, $\log(R_r(k)-1)\ge HsA\ge rk\log r/80$.
For $k\ge2^{16}$ and $\log(r/k)\ge12$, set
\[
 b=\begin{cases}
 \log(r/k)/24,&12\le\log(r/k)<20,\\
 \log(r/k)/20,&\log(r/k)\ge20,
 \end{cases}
 \qquad A=\ceil{brk/(Hs)},\qquad d=\floor{0.501k}.
\]
Let $n_H=J_H=1$, $a_{H1}=A$ and, for $i<H$, let
$p_i=\ceil{\pi(H-i)k}$ and $J_i=J$, where $\pi>0$.
Since $d\le0.501k$ and $p_i\ge\pi(H-i)k$, a sufficient condition
for \eqref{eq:S2} is
\begin{equation}\label{eq:S5}
 \pi[J\log X-(J+1)\log(X-1)]>0.501J(J+1).
\end{equation}
The choices of $H,X,J$ below satisfy
\[
 3\le H\le\log(r/k),\qquad 3\le X\le(r/k)^{1/4},\qquad
 J+1\ge X,\qquad b/H\le0.21.
\]
As $0.499k\le s<k/2$, we have $r/12\le A\le br/(0.499H)+1<0.43r$.

For any positive integers $a_{ih}$ summing to $A$ in each row,
let
\[
 m_{ih}=\ceil{2.001a_{ih}/k+1.001J_i(\log(r/k)+3)}.
\]
Since $r/k\ge2^{12}$,
\[
 1\le\frac{m_{ih}}{J_i}
 \le\frac{2.001A}{k}+1.001(\log(r/k)+3)+1<\frac rk.
\]
Since $m_{ih}/J_i<r/k$, we have
$\log(em_{ih}/J_i)<\log(r/k)+3$.
Moreover, $k\ge2^{16}$ implies
$2.001(1-4/k)>2$ and $1.001(1-4/k)>1$.
By the definition of $m_{ih}$,
\[
 m_{ih}\left(1-\frac4k\right)
 > \frac{2a_{ih}}k+J_i(\log(r/k)+3)
 > \frac{2a_{ih}}k+J_i\log\frac{em_{ih}}{J_i}.
\]
Thus \eqref{eq:P2} holds with $q=k$, $a=a_{ih}$,
$m=m_{ih}$ and $J=J_i$.

Put $M=\max_{i\in[H]}\sum_{h=1}^{n_i}m_{ih}$.
For each $i\in[H]$ choose disjoint sets $S_{ih}\subseteq[M]$
of sizes $m_{ih}$, $h\in[n_i]$. For each $i,h$, apply
Lemma~\ref{layer} to $[2^{a_{ih}}]$ and index the $m_{ih}$
layers by $g\in S_{ih}$.

In each column $j$, reserve one distinct colour for each
position $(i,j,h)$. At $(i,j,h)$, assign this colour to
$\{u,v\}\in\binom{[2^{a_{ih}}]}{2}$ if $u$ and $v$ are
adjacent in fewer than $J_i$ of the layers indexed by $S_{ih}$.
If $u$ and $v$ are adjacent in at least $J_i$ such layers,
assign to $\{u,v\}$ the list of the $J_i$ smallest indices of
these layers, in increasing order. By Lemma~\ref{layer}(ii), the
graph on $[2^{a_{ih}}]$ whose edges are assigned the colour
reserved for $(i,j,h)$ is $K_k$-free.
For each $g\in S_{ih}$, the graph $G_{ijh}(g)$ is a subgraph
of the layer indexed by $g$. By Lemma~\ref{layer}(i), it is $K_k$-free, and
we may take $\varphi_{ijh,g}$ to be a proper vertex colouring
of that layer with values in $\{0,1\}^d$.

Since $n_H=J_H=1$, the numbers of colours per column satisfy
\[
 \begin{aligned}
 N&=\sum_{i=1}^H n_i=(H-1)(X-1)+1\le H(X-1),\\
 M&\le 2.001A/k+(X-1)[1+1.001J(\log(r/k)+3)].
 \end{aligned}
\]

For $i<H$, set
\[
 \begin{aligned}
 C&=X\log X-2(X-1)(\log e)/28,\\
 D&=2(X-1)\log28+\log((X-1)!),\\
 t_i&=\ceil{[A+Dp_i+X(\log(r+1)+2)]/C}.
 \end{aligned}
\]
We have $C>1.4X$ and $1<D/C<5$. Indeed, $X!\ge(X/e)^X$
gives $D>X\log X>C$, while $(X-1)!\le(X/2)^{X-1}$ gives
\[
 \frac CX\ge\log X-0.104,\qquad
 \frac DC\le\frac{2\log28+\log X-1}{\log X-0.104}<5
 \qquad(X\ge5).
\]
For $X\in\{3,4\}$, the bounds $C>1.4X$ and $1<D/C<5$ follow
by direct substitution.

Since $\sum_{i<H}p_i\le\pi kH(H-1)/2+H-1$ and
$sA\le brk/H+s$, the bounds on $A,M,N$ yield
\begin{equation}\label{eq:S6}
 \begin{aligned}
 \frac{X\sum_{i<H}t_i+s(M+N)}r
 &\le\frac{X(H-1)}C
 \left(\frac{b}{0.499H}+\frac{kD\pi H}{2r}\right)+\frac{2.001b}H\\
 &\quad+\frac{k(X-1)}{2r}[H+1+1.001J(\log(r/k)+3)]+0.0001.
 \end{aligned}
\end{equation}
The rounding errors in $A,p_i,t_i$ and the logarithmic term in
$t_i$ contribute at most
\[
 \begin{aligned}
 &\frac{X(H-1)}{Cr}[1+D+C+X(\log(r+1)+2)]+\frac{2.001s}{kr}\\
 &\qquad\le\frac{HX}r(11+\log(r+1))
 \le\frac{(\log r)(12+\log r)}{16r^{3/4}}<0.0001,
 \end{aligned}
\]
since $X\le r^{1/4}/16$ and the last fraction decreases for
$\log r\ge28$.

Since $A\ge r/12>X$, positive decompositions of $A$ exist.
The bound in \eqref{eq:S6} holds uniformly over all such
decompositions. If its right side is at most one, then
$Xt_i\le r$ for every $i<H$.
Also $t_i\ge Dp_i/C>p_i$. Applying $\ln x\le x-1$ at
$x=t_i/(28p_i)$ gives
\begin{equation}\label{eq:S7}
 p_i\log(et_i/p_i)\le p_i\log28+t_i(\log e)/28.
\end{equation}
By \eqref{eq:S7}, the right side of \eqref{eq:S4} is at least
\[
 Ct_i-Dp_i-X\log(r+1)\ge A+2X.
\]
We may therefore choose the $a_{ih}$ and $D_{ih}$ as in
\eqref{eq:S1} while retaining \eqref{eq:S6}.

For $12\le\log(r/k)<24$, choose $H,X,J,\pi$ according to the table.
The last two columns bound the right side of \eqref{eq:S6} at the
left endpoint and in the limit from below at the right endpoint.
\[
 \begin{array}{c|rrrr|cc}
 \log(r/k)&H&X&J&\pi&\text{left endpoint}&\text{right endpoint}\\ \hline
 {[12,15)}&3&3&4&7.5&0.864&0.980\\
 {[15,20)}&5&5&13&42&0.959&0.939\\
 {[20,24)}&8&9&36&215&0.996&0.995
 \end{array}
\]
Substitution using \eqref{eq:log-estimate} gives the tabulated
bounds and shows that the left side of \eqref{eq:S5} exceeds
the right side by more than $0.02$ in each row.
As a function of $x=\log(r/k)$, the right side of \eqref{eq:S6}
is convex on each interval, since $b$ is linear there and both
$2^{-x}$ and $(x+3)2^{-x}$ are convex for $x\ge12$.
It is therefore less than one throughout $12\le\log(r/k)<24$.

For $\log(r/k)\ge24$, again write $x=\log(r/k)$ and take
\[
 H=\floor{\tfrac12\log(r/k)},\quad X=\floor{(r/k)^{1/4}/5.5},
 \quad J=\floor{2X\ln X},\quad \pi=1.42X^2\ln X.
\]
Here $H\ge12$, $X\ge11$, so $x<2(H+1)\le13H/6$
and $2^{x/4}<5.5(X+1)\le6X$. Hence
\[
 \frac{6x}{13}\le H\le\frac x2,\qquad
 5.5X\le2^{x/4}<6X.
\]
Since $J+1>2X\ln X$,
\[
 (J+1)\ln\frac X{X-1}-\ln X>\frac{J+1}{2X}.
\]
Thus \eqref{eq:S5} follows from
$2\cdot0.501XJ\ln2\le4\cdot0.501(\ln2)X^2\ln X<\pi$.

For $X\ge11$, the bounds on $C,D$ give
\[
 D/C<3.7,\qquad C/X\ge x/4-2.7\ge0.15(x-2).
\]
Since $1.42\ln2<1$ and $5.5>2^{9/4}$, we have
$\pi\le X^2\log X\le X^2(x-9)/4$.
Together with $b(H-1)/H\le(x-2)/20$, this yields
\[
 \frac{X(H-1)}C\left(\frac b{0.499H}+\frac{kD\pi H}{2r}\right)
 \le\frac1{3\cdot0.499}
 +\frac{3.7x^2(x-9)2^{-x/4}}{32\cdot5.5^3}<0.67+0.1.
\]
Also $2.001b/H\le2.001\cdot13/120<0.217$. Since $J\le XH$
and $x+3\le3H$,
\[
 \frac{k(X-1)}{2r}[H+1+1.001J(x+3)]
 \le\frac{2kX^2H^2}{r}
 \le\frac{x^2 2^{-x/2}}{2\cdot5.5^2}<0.003.
\]
Both $x^2(x-9)2^{-x/4}$ and $x^2 2^{-x/2}$ decrease for $x\ge24$.
Thus the right side of \eqref{eq:S6} is less than one.

By \eqref{eq:S3}, for $k\ge2^{16}$ and $\log(r/k)\ge12$,
\[
 \log(R_r(k)-1)\ge HsA\ge brk.
\]
For $\log(r/k)\ge20$, the bound with denominator $20$ also implies
the bound with denominator $24$.
\end{proof}

\subsection{Proof of Proposition~\ref*{array}}
\label{sec:array}

We first give the colouring construction used in the induction on $r$.

Let $r\ge2$, $k\ge3$, $H\ge2$ and $s,a,m,p,p_1,\ldots,p_{H-1}\ge1$
be integers. The vertices are all arrays $R=(R_{ij})\in\A^{H\times s}$
with $\A=[2^a]$. Two distinct arrays $R,R'$ split at the
lexicographically first position $(i,j)$ with $R_{ij}\ne R'_{ij}$.

Let $\mathcal O,\mathcal B_1,\ldots,\mathcal B_H$ be pairwise disjoint
sets of indices with $|\mathcal O|+\sum_i|\mathcal B_i|=m$.
Column $j$ has the $m$ colours $(j,c)$ for
$c\in\mathcal O\cup\bigcup_i\mathcal B_i$. Indices in $\mathcal O$
are shared by all rows, and those in $\mathcal B_i$ are reserved
for row $i$. Each row $i<H$ has two further sets of colours
\[
 (\mathrm P,i,b')\quad(b'\in[p]),\qquad
 (\mathrm C,i,b')\quad(b'\in[p_i]),
\]
where $\mathrm P,\mathrm C$ are distinct labels.

For $b>0$ and integers $n,z,q$ assume
\begin{equation}\label{eq:G1}
 \begin{gathered}
 sm+(H-1)p+\sum_{i<H}p_i\le r,\qquad Hsa\ge brk,\\
 2\le n<z\le n^2/4,\qquad q\ge3,\qquad q+(H+1)z<k.
 \end{gathered}
\end{equation}
Let $Y\ge2$ and $X\ge6$ be integers. Take $(c',\gamma)=(2,1.5)$
or, if $X\ge100$, $(c',\gamma)=(1.12,7)$. Put $J=\ceil{c'X\ln X}$.
In each row $i$, assign to every $\{\xi,\zeta\}\in\pairs{\A}$ either
an index in $\mathcal B_i$ or an ordered list of $J$ distinct indices
in $\mathcal O$. The assignment is common to all columns.
Let $E_{i,c}$ consist of the pairs assigned $c$ or a list containing
$c$. For $w_*>0$ we require
\begin{equation}\label{eq:G2}
 \begin{gathered}
 (\A,E_{i,c})\text{ is }K_q\text{-free}
 \quad(c\in\mathcal O\cup\mathcal B_i),\\
 h_{i,c}:\A\to[2^{w_*}]\text{ properly colours }(\A,E_{i,c})
 \quad(c\in\mathcal O).
 \end{gathered}
\end{equation}

Put $K=k/s$, $\kappa=0.99K$, $x=\log X$, $y=\log Y$ and $Q=2^{\ceil x}$.
For $0<g<x/2$ set
\[
 d_0=\floor{gK/\log Q},\quad D=d_0+1,\quad M_P=Q^{d_0},\qquad
 W_*=\gamma XJn\bigl((2H-1)w_*+(\log r+5)n\bigr).
\]
The condition on $p$ is
\begin{equation}\label{eq:G4}
 \frac{a/p+4\log Q+6}{K}+\frac{0.47g^2QK}{n}
 +\frac{1.64g}{n}\sqrt{\frac{QW_*}{p}}<g.
\end{equation}
In each row $i<H$ put $w=H-i+1$. Choose $0<c\le d$, $1/2\le d<1$
and an integer $M_D\ge2$, possibly depending on $i$, and put
\[
 M_C=2^{\floor{c\kappa y}},\qquad M_Q=2^{\floor{d\kappa y}}.
\]
Define
\begin{equation}\label{eq:G6a}
 \varepsilon_C=\frac{a/p_i+7}{c\kappa y},\qquad
 \varepsilon_D=\frac{a/p_i+\log k+5}{\log M_D},\qquad
 \varepsilon_Q=\frac{(w-1)a/p_i+\log k+6}{d\kappa y}.
\end{equation}
The condition on $p_i$ is
\begin{equation}\label{eq:G8}
 \varepsilon_C+2\varepsilon_D+2\varepsilon_Q
 +\frac{2waY\ln2}{p_i z}+\frac{Yn^2\ln Y}{4z^2}<1.
\end{equation}
We suppress the row index on $w,c,d,M_C,M_D,M_Q$, the three
errors in \eqref{eq:G6a} and the maps chosen separately in each row.

With this notation in place, we can now state the key lemma
underlying our second construction. 
\begin{lemma}\label{lem:array-construction}
Let $K\ge70$, $s\ge1024$ and $d_0\ge1$. Assume \eqref{eq:G1} and
\eqref{eq:G4}, with \eqref{eq:G2} in every row and \eqref{eq:G8}
in every row $i<H$. Suppose that
\begin{equation}\label{eq:G10a}
 \beta=\min_{i<H}\left\{\frac{1-c-d}{2}-\frac{300}{s}
 \left(\log s+1+\frac{\log M_D}{Ky}\right)\right\}>0.
\end{equation}
Put
\begin{align}
 \delta_C&=rks\,2^{-\beta y(0.0099k)^2},\label{eq:G10}\\
 \delta_P&=r s^{k-1}M_P^{sk}X^{D(k-1)-\binom k2}.\label{eq:G11}
\end{align}
If $\delta_C+\delta_P<1$, the complete graph on the $2^{Hsa}$ arrays
admits an $r$-colouring with no monochromatic $K_k$. The chromatic
numbers of the graphs of colours $(\mathrm C,i,b')$ and $(\mathrm P,i,b')$
are at most $M_C^s$ and $M_P^s$, respectively. For $(j,c)$ the
bound is $2^{Hw_*}$ if $c\in\mathcal O$ and $2^a$ if $c\in\mathcal B_i$.
\end{lemma}

\begin{proof}
Let $\mathbb{F}_Q$ be a field of order $Q$ and identify
$\mathbb{F}_Q^{d_0}$ with $[M_P]$.
For each $b'\in[p]$ and $\xi\in\A$, independently choose
$(U_\xi,V_\xi)$ uniformly from the pairs in
$(\mathbb{F}_Q^{d_0})^2$ satisfying $U_\xi\cdot V_\xi=1$,
suppressing $b'$ in the vector notation.
Join $\xi<\zeta$ in $G_{b'}$ if and only if $U_\xi\cdot V_\zeta=0$.
As in the proof of Lemma~\ref{lem:pattern}, the matrix on a clique
is unit lower triangular of rank at most $d_0$, so $G_{b'}$
is $K_D$-free. Since equal $U$-vectors correspond to nonadjacent
vertices, $P_{b'}(\xi)=U_\xi$ properly colours $G_{b'}$.
For $T_{\xi\zeta}=\{b'\in[p]:\{\xi,\zeta\}\in E(G_{b'})\}$
and $t_{\xi\zeta}=|T_{\xi\zeta}|$, we require
\begin{equation}\label{eq:G3}
 T(S)=\sum_{\{\xi,\zeta\}\in\pairs S}t_{\xi\zeta}\ge W_*
 \qquad\left(S\in\binom{\A}{n}\right).
\end{equation}

For fixed $S\in\binom{\A}{n}$, relabel $S$ in increasing order
by $[n]$. Then $T(S)$ is a sum of $p$ independent
copies of the edge count $T_1$ in the same construction on $[n]$.
Write $\mathbb E_0,\Pr_0$ for expectation and probability when all
$2n$ vectors are independent and uniform in $\mathbb F_Q^{d_0}$,
before conditioning on $U_j\cdot V_j=1$. For $\lambda>0$ put
\[
 W_j(\nu)=e^{-\lambda\sum_{i=1}^j\mathbf1_{\{U_i\cdot\nu=0\}}},
 \qquad Z_j=M_P^{-1}\sum_{\nu\in\mathbb F_Q^{d_0}}W_j(\nu)\quad(0\le j\le n).
\]
Each diagonal equation holds independently with probability
$(1-1/M_P)/Q\ge1/(2Q)$. Under $\Pr_0$, conditional on all $U_j$,
averaging over the independent $V_j$ gives
\[
 \mathbb E e^{-\lambda T_1}\le(2Q)^n\mathbb E_0 e^{-\lambda T_1}
 =(2Q)^n\mathbb E_0\prod_{j=1}^n Z_{j-1}.
\]
For $j\in[n]$, put
\[
 R_j=\frac1{M_P}\sum_{\nu\in\mathbb F_Q^{d_0}}
 W_{j-1}(\nu)\mathbf1_{\{U_j\cdot\nu=0\}}.
\]
By the definition of $W_j$,
\[
 Z_j=Z_{j-1}-(1-e^{-\lambda})R_j.
\]
Under $\Pr_0$, conditional on $U_1,\ldots,U_{j-1}$,
the vector $U_j$ is uniformly distributed on $\mathbb F_Q^{d_0}$.
Thus
\[
 \mathbb E_0[R_j\mid U_1,\ldots,U_{j-1}]
 \ge\frac{Z_{j-1}}Q.
\]
For linearly independent vectors $\nu,\nu'$, the random variables
$U_j\cdot\nu$ and $U_j\cdot\nu'$ are independent.
Since each nonzero vector has $Q-1$ nonzero scalar multiples
and $0<W_{j-1}(\nu)\le1$, we obtain
\[
 \operatorname{Var}_0(R_j\mid U_1,\ldots,U_{j-1})
 \le\frac{Q-1}{QM_P^2}\sum_{\nu\ne0}W_{j-1}(\nu)
 \le\frac{Z_{j-1}}{M_P}.
\]

Put $\eta=3(1-e^{-\lambda})/(4Q)$. Since
$1-e^{-\eta}\le\eta$, the inequality
$Z_j>e^{-\eta}Z_{j-1}$ implies
$R_j<3Z_{j-1}/(4Q)$. By Chebyshev's inequality,
\[
 Z_{j-1}\Pr_0\left(
 Z_j>e^{-\eta}Z_{j-1}\mid U_1,\ldots,U_{j-1}
 \right)
 \le\frac{16Q^2}{M_P}=:B.
\]

Let
\[
 I=\{j\in[n]:Z_j\le e^{-\eta}Z_{j-1}\}.
\]
Fix $I_0=\{j_1<\cdots<j_h\}\subseteq[n]$.
On the event $I=I_0$, we have
$Z_{j_\ell-1}\le e^{-(\ell-1)\eta}$ for every $\ell\in[h]$,
since $1=Z_0\ge Z_1\ge\cdots\ge Z_n$. Thus,
\[
 \prod_{j\in I_0}Z_{j-1}
 \le e^{-\eta\binom h2}.
\]
It follows that
\[
\begin{aligned}
 \mathbb E_0\left[
 \mathbf1_{\{I=I_0\}}\prod_{j=1}^n Z_{j-1}\right]
 &\le e^{-\eta\binom h2}
 \mathbb E_0\left[
 \prod_{j\notin I_0}
 \left(Z_{j-1}
 \mathbf1_{\{Z_j>e^{-\eta}Z_{j-1}\}}\right)
 \right]\le e^{-\eta\binom h2}B^{n-h},
\end{aligned}
\]
where the last inequality follows by successive conditioning
on $U_1,\ldots,U_{j-1}$ for $j\notin I_0$ in decreasing order.

Since $\ln(1/B)+\eta/2\le gK\ln2$, we have
\[
 B^{-h}e^{-\eta\binom h2}
 \le\exp\left(hgK\ln2-\frac{\eta h^2}{2}\right)
 \le\exp\left(\frac{(gK\ln2)^2}{2\eta}\right).
\]
Summing over all $I_0\subseteq[n]$ gives
\[
 \mathbb E e^{-\lambda T_1}
 \le (2Q)^n\mathbb E_0\prod_{j=1}^n Z_{j-1}
 \le (4QB)^n
 \exp\left(\frac{(gK\ln2)^2}{2\eta}\right).
\]
Substituting $B=16Q^2/M_P$ and
$\eta=3(1-e^{-\lambda})/(4Q)$ and using
$M_P\ge2^{gK}/Q$, we obtain
\[
 \log\mathbb E e^{-\lambda T_1}
 \le n(4\log Q+6-gK)
 +\frac{2g^2K^2Q\ln2}{3(1-e^{-\lambda})}.
\]
By independence, Markov's inequality and the union bound,
for every $\lambda>0$,
\[
 \Pr\left(T(S)<W_*\text{ for some }S\in\binom{\A}{n}\right)
 \le 2^{an}e^{\lambda W_*}
 \left(\mathbb E e^{-\lambda T_1}\right)^p.
\]
Using $(1-e^{-\lambda})^{-1}\le1+1/\lambda$ and
$\min_{\lambda>0}(u/\lambda+v\lambda)=2\sqrt{uv}$
for $u,v>0$, we obtain
\[
\begin{aligned}
 \inf_{\lambda>0}
 \frac{1}{pnK}\log\left(
 2^{an}e^{\lambda W_*}
 \left(\mathbb E e^{-\lambda T_1}\right)^p
 \right)\le
 \frac{a/p+4\log Q+6}{K}-g
 +\frac{2g^2QK\ln2}{3n}
 +\frac{2g}{n}\sqrt{\frac{2QW_*}{3p}}
 <0,
\end{aligned}
\]
where the last inequality follows from \eqref{eq:G4}.
Thus, we may fix a choice of $G_1,\ldots,G_p$ for which
\eqref{eq:G3} holds.

We next construct the maps $A_i$ satisfying \eqref{eq:G5}.
For a column $V=(V_1,\ldots,V_H)\in\A^H$,
$i\in[H]$ and $c\in\mathcal O$, write
\[
 V_{\ge i}=(V_d)_{d=i}^H,\qquad
 V[c]=(h_{d,c}(V_d))_{d=1}^H,\qquad
 V_{>i}[c]=(h_{d,c}(V_d))_{d=i+1}^H.
\]
For each $i<H$, $c\in\mathcal O$ and distinct
$a_1,a_2\in[2^{w_*}]$, let
\[
 g_{i,c,a_1,a_2}:[2^{w_*}]^{H-i}\to\{0,1\}^p
\]
be a random map whose values are chosen independently
and uniformly from $\{0,1\}^p$, independently over all
choices of $i,c,a_1,a_2$.

For $0\le t\le p$, put
\[
 L_t=\floor{\frac{t}{\gamma XJ}}.
\]
Let $i<H$ and $\xi=V_i<\zeta$, and suppose that
$\{\xi,\zeta\}$ is assigned the ordered list
$(\ell_1,\ldots,\ell_J)$ in row $i$.
Put $t=t_{\xi\zeta}$. By \eqref{eq:G2},
$h_{i,c}(\xi)\ne h_{i,c}(\zeta)$ for every
$c\in\{\ell_1,\ldots,\ell_J\}$.
Define $A_i(V,\zeta)\in\{0,1\}^{JL_t}$ by concatenating,
in the order $c=\ell_1,\ldots,\ell_J$, the first $L_t$
coordinates of the vectors
\[
 g_{i,c,h_{i,c}(\xi),h_{i,c}(\zeta)}
 \bigl(V_{>i}[c]\bigr).
\]
If $L_t=0$, then $A_i(V,\zeta)$ is the empty vector.
We claim that the maps $g_{i,c,a_1,a_2}$ can be chosen
so that the following property holds simultaneously for
all $i<H$ and $c\in\mathcal O$.
Let $S\subseteq\A$ be an $n$-element clique in $(\A,E_{i,c})$.
For each $\xi\in S$, let $V^\xi,\widetilde V^\xi\in\A^H$
satisfy
\[
 V_i^\xi=\widetilde V_i^\xi=\xi,\qquad
 V^\xi_{>i}[c]\ne\widetilde V^\xi_{>i}[c].
\]
Then
\begin{equation}\label{eq:G5}
 A_i(V^\xi,\zeta)\ne A_i(\widetilde V^\xi,\zeta)
 \quad\text{for some }\xi,\zeta\in S\text{ with }\xi<\zeta.
\end{equation}

Fix $i,c,S$ and the columns $V^\xi,\widetilde V^\xi$
for $\xi\in S$. Let $\mathcal E$ be the event that, for every
$\xi,\zeta\in S$ with $\xi<\zeta$, the two vectors
\[
 g_{i,c,h_{i,c}(\xi),h_{i,c}(\zeta)}
 \bigl(V^\xi_{>i}[c]\bigr)
 \quad\text{and}\quad
 g_{i,c,h_{i,c}(\xi),h_{i,c}(\zeta)}
 \bigl(\widetilde V^\xi_{>i}[c]\bigr)
\]
agree in their first $L_{t_{\xi\zeta}}$ coordinates.
Since $c$ belongs to the list assigned to every
$\{\xi,\zeta\}\in\pairs S$ in row $i$, the failure of
\eqref{eq:G5} implies $\mathcal E$.

By \eqref{eq:G2}, $h_{i,c}$ is injective on $S$.
Thus the ordered pairs $(h_{i,c}(\xi),h_{i,c}(\zeta))$
are distinct as $\xi<\zeta$ range over $S$, so the corresponding
random maps are independent. Each map is evaluated at two
distinct arguments. Consequently,
\[
 \Pr(\mathcal E)
 =\prod_{\substack{\xi,\zeta\in S\\ \xi<\zeta}}
 2^{-L_{t_{\xi\zeta}}}
 \le 2^{-W_*/(\gamma XJ)+\binom n2},
\]
where the inequality follows from \eqref{eq:G3} and
$L_t\ge t/(\gamma XJ)-1$.

Write $S=\{\xi_1<\cdots<\xi_n\}$.
For fixed $i$ and $c$, the event $\mathcal E$ is determined by
\[
 \left(
 h_{i,c}(\xi_a),
 V^{\xi_a}_{>i}[c],
 \widetilde V^{\xi_a}_{>i}[c]
 \right)_{a=1}^n
 \quad\text{and}\quad
 \left(t_{\xi_a\xi_b}\right)_{1\le a<b\le n}.
\]
There are at most
\[
 2^{(2(H-i)+1)w_*n}(p+1)^{\binom n2}
 \le 2^{(2H-1)w_*n}(p+1)^{\binom n2}
\]
possible choices of these data.
By the union bound, the probability that \eqref{eq:G5}
fails for some admissible choice of $i,c,S$ and the columns
is at most
\[
\begin{aligned}
 Hm\,2^{(2H-1)w_*n}(p+1)^{\binom n2}
 2^{-W_*/(\gamma XJ)+\binom n2}\le r^2(4r)^{\binom n2}(32r)^{-n^2}<1,
\end{aligned}
\]
by the definition of $W_*$, since $Hm\le r^2$,
$p+1\le2r$ and $n\ge2$. Thus, we may fix a choice of the maps $g_{i,c,a_1,a_2}$
for which \eqref{eq:G5} holds.

In both ranges of $X$, $(c'+1/(X\ln X))\ln2<\gamma(c'-1)$.
Thus for $t\in[p]$,
\[
 J^2L_t\ln2\le\frac{Jt\ln2}{\gamma X}
 <(c'-1)t\ln X\le t[J\ln(X/(X-1))-\ln X].
\]
By Lemma~\ref{predict} with $h=J$ there is a map
$f_t:\{0,1\}^{JL_t}\to[X]^t$ with $|E_t(\alpha)|<J$ for all
$\alpha\in[X]^t$. Define $E_t(\alpha)$ as in Lemma~\ref{predict}
for $f_t$ and fix an injection
$\rho_{t,\alpha}:E_t(\alpha)\to\{0,\ldots,J-1\}$.

For the colours $(\mathrm C,i,b')$ we use the following elementary
bound. For positive integers $p,N,M,k$ and $0<\varepsilon<1$ with
$(\log N)/p+\log k+5\le\varepsilon\log M$, there exist maps
$\pi_1,\ldots,\pi_p:[N]\to[M]$ such that
\begin{equation}\label{eq:G6}
 \sum_{l=1}^p(j-|\pi_l(S)|)\le\varepsilon p(j-1)
 \qquad(S\subseteq[N],\ 1\le j=|S|\le k).
\end{equation}
Indeed, choose the values of the maps
$\pi_1,\ldots,\pi_p:[2N]\to[M]$
independently and uniformly at random.
Fix $S=\{x_1,\ldots,x_j\}\subseteq[2N]$ with $2\le j\le k$.
For each $\ell\in[p]$, we have
\[
 j-|\pi_\ell(S)|
 =\bigl|\{b\in\{2,\ldots,j\}:
 \pi_\ell(x_b)\in
 \{\pi_\ell(x_1),\ldots,\pi_\ell(x_{b-1})\}\}\bigr|.
\]
Conditional on $\pi_\ell(x_1),\ldots,\pi_\ell(x_{b-1})$,
the probability that
$\pi_\ell(x_b)\in
\{\pi_\ell(x_1),\ldots,\pi_\ell(x_{b-1})\}$
is at most $(b-1)/M\le k/M$.
By successive conditioning and independence of the maps,
the probability that this condition holds for any specified
$d$ distinct pairs $(\ell,b)\in[p]\times\{2,\ldots,j\}$
is at most $(k/M)^d$.
Since there are $p(j-1)$ such pairs, the union bound gives
\[
 \Pr\left(
 \sum_{\ell=1}^p(j-|\pi_\ell(S)|)
 >\varepsilon p(j-1)\right)
 \le 2^{p(j-1)}(k/M)^{\varepsilon p(j-1)}.
\]
As $\varepsilon\log(M/k)\ge(\log N)/p+5$,
the expected number of subsets violating \eqref{eq:G6}
is at most
\[
\begin{aligned}
 \sum_{j=2}^k(2N)^j2^{p(j-1)}
 (k/M)^{\varepsilon p(j-1)}\le 2N\sum_{j=2}^k2^{(1-4p)(j-1)}
 \le\frac{2N}{7}<N.
\end{aligned}
\]

Therefore, there is a choice of $\pi_1,\ldots,\pi_p$ for which
fewer than $N$ subsets of $[2N]$ violate \eqref{eq:G6}.
Deleting one element from each such subset leaves more than
$N$ elements. Restricting the maps to any $N$ remaining
elements and identifying them with $[N]$ proves \eqref{eq:G6}.
Fix a row $i<H$. Apply \eqref{eq:G6} with $p_i$ maps and
$\varepsilon_C,\varepsilon_D,\varepsilon_Q$ from \eqref{eq:G6a}
to obtain, respectively,
\[
 C_{b'}:\A\to[M_C],\quad D_{b'}:\A\to[M_D],\quad
 Q_{b'}:\A^{w-1}\to[M_Q]\qquad(b'\in[p_i])
\]
for sets of size at most $2,k,k$. Indeed, \eqref{eq:G8} makes
all three errors less than one, so rounding down $c\kappa y$ and
$d\kappa y$ costs less than one in the hypothesis of \eqref{eq:G6}.
For $V=(\xi,V')\in\A^w$ put $B_{b'}(V)=(D_{b'}(\xi),Q_{b'}(V'))$.

We choose maps $N_{b'}:\pairs{[M_D]\times[M_Q]}\to[Y]$ as follows.
For $z$-sets $S,T\subseteq\A^w$ put $S_1=\{V_1:V\in S\}$ and
$T_1=\{W_1:W\in T\}$. Whenever $S_1\cap T_1=\varnothing$ and
$|S_1||T_1|\le n^2/4$, we require that for every
$\alpha:S_1\times T_1\to[Y]^{p_i}$ there exist
$V\in S$, $W\in T$ and $b'\in[p_i]$ satisfying
\begin{equation}\label{eq:G7}
 \begin{gathered}
 C_{b'}(V_1)\ne C_{b'}(W_1),\qquad B_{b'}(V)\ne B_{b'}(W),\qquad
 N_{b'}(\{B_{b'}(V),B_{b'}(W)\})=\alpha(V_1,W_1)_{b'}.
 \end{gathered}
\end{equation}

Fix $S,T,\alpha$. For each $\xi\in S_1\cup T_1$, put
\[
 U_\xi=\{V'\in\A^{w-1}:(\xi,V')\in S\cup T\},
\]
and for each integer $\ell\ge1$, let
\[
 A_\ell=\{\xi\in S_1\cup T_1:|U_\xi|\ge\ell\}.
\]
Then
\[
 \sum_{\ell\ge1}|A_\ell|
 =\sum_{\xi\in S_1\cup T_1}|U_\xi|=2z.
\]

For each $b'\in[p_i]$, partition $S\cup T$ into the classes
$\{\xi\}\times U_\xi$.
Among the classes with the same value of $D_{b'}(\xi)$,
retain one of maximum size and discard the others.
The number of retained classes of size at least $\ell$
is exactly $|D_{b'}(A_\ell)|$.
Thus, by \eqref{eq:G6} and $|A_\ell|\le2z\le k$,
the total number of vectors discarded over all $b'\in[p_i]$
is
\[
\begin{aligned}
 \sum_{\ell\ge1}\sum_{b'=1}^{p_i}
 \bigl(|A_\ell|-|D_{b'}(A_\ell)|\bigr)
\le\varepsilon_Dp_i\sum_{\ell\ge1}|A_\ell|=2z\varepsilon_Dp_i.
\end{aligned}
\]

Within each retained class $\{\xi\}\times U_\xi$,
retain one vector $(\xi,V')$ for each distinct value
of $Q_{b'}(V')$.
By \eqref{eq:G6} and $|U_\xi|\le2z\le k$, the total
number of additional deletions is at most
\[
\begin{aligned}
 \sum_{\xi\in S_1\cup T_1}\sum_{b'=1}^{p_i}
 \bigl(|U_\xi|-|Q_{b'}(U_\xi)|\bigr)
 &\le\varepsilon_Qp_i
 \sum_{\xi\in S_1\cup T_1}|U_\xi|=2z\varepsilon_Qp_i.
\end{aligned}
\]
Thus, for each $b'\in[p_i]$, the map $B_{b'}$ is injective
on the set of vectors retained for $b'$ after both deletion steps.
By \eqref{eq:G6}, at least $(1-\varepsilon_C)p_i z^2$ triples
$(V,W,b')\in S\times T\times[p_i]$ initially satisfy
$C_{b'}(V_1)\ne C_{b'}(W_1)$. Each deletion removes at most $z$
triples, leaving at least $\rho p_i z^2$, where
$\rho=1-\varepsilon_C-2\varepsilon_D-2\varepsilon_Q$.
Since $S_1\cap T_1=\varnothing$, injectivity on the retained
vectors ensures that distinct surviving triples prescribe
values at distinct arguments of $N_{b'}$ or use different maps.
Choosing the entries independently and uniformly, the probability
of failure for some $S,T,\alpha$ in this row is at most
\[
 2^{2waz}Y^{p_i n^2/4}\exp(-\rho p_i z^2/Y)<1
\]
by \eqref{eq:G8}. Fix such maps separately in each row.

For each array $R$ and row $i<H$ put
\[
 W^C_{b'}(R)=(C_{b'}(R_{ij}))_{j=1}^s,\qquad
 W^P_{b'}(R)=(P_{b'}(R_{ij}))_{j=1}^s.
\]
The edge colouring depends on functions chosen separately in each row,
\[
 F^C_{b'}:\pairs{[M_C]^s}\to[Y]\quad(b'\in[p_i]),\qquad
 F^P_{b'}:\pairs{[M_P]^s}\to[X]\quad(b'\in[p]).
\]
For an edge $RR'$ splitting at $(i,j)$ assume
$\xi=R_{ij}<R'_{ij}=\zeta$. If $\{\xi,\zeta\}\in E_{i,c}$ for
$c\in\mathcal B_i$, give $RR'$ colour $(j,c)$. Otherwise let
$(\ell_1,\ldots,\ell_J)$ be the list assigned to $\{\xi,\zeta\}$
in row $i$. For $i=H$ use $(j,\ell_1)$. For $i<H$ let $V,W$ be the
$j$th columns of $R,R'$. Use $(\mathrm C,i,b')$ for the least
$b'\in[p_i]$, if any, satisfying
\begin{equation}\label{eq:array-C-rule}
 \begin{gathered}
 C_{b'}(\xi)\ne C_{b'}(\zeta),\qquad
 B_{b'}(V_{\ge i})\ne B_{b'}(W_{\ge i}),\\
 N_{b'}(\{B_{b'}(V_{\ge i}),B_{b'}(W_{\ge i})\})
 =F^C_{b'}(\{W^C_{b'}(R),W^C_{b'}(R')\}).
 \end{gathered}
\end{equation}
If no such $b'$ exists, put $t=t_{\xi\zeta}$. For $t=0$ use $(j,\ell_1)$.
For $t>0$ write $T_{\xi\zeta}=\{b_1<\cdots<b_t\}$ and put
\[
 A=A_i(V,\zeta),\qquad
 \alpha_h=F^P_{b_h}(\{W^P_{b_h}(R),W^P_{b_h}(R')\})\quad(h\in[t]).
\]
The two words differ at $j$ since $\{\xi,\zeta\}\in E(G_{b_h})$.
The colour of $RR'$ is
\[
 \begin{cases}
 (\mathrm P,i,b_h),& A\notin E_t(\alpha),\quad
 h=\min\{l\in[t]:f_t(A)_l=\alpha_l\},\\
 (j,\ell_h),& A\in E_t(\alpha),\quad h=1+\rho_{t,\alpha}(A).
 \end{cases}
\]

Fix $i\in[H]$, $j\in[s]$ and $c\in\mathcal B_i$.
Let $S$ be a clique of colour $(j,c)$.
By the colouring rule, any two distinct arrays $R,R'\in S$
split at $(i,j)$ and satisfy
\[
 \{R_{ij},R'_{ij}\}\in E_{i,c}.
\]
Thus the entries $R_{ij}$, $R\in S$, are pairwise distinct
and form a clique in $(\A,E_{i,c})$.
Therefore, $|S|<q<k$ by \eqref{eq:G2} and \eqref{eq:G1}.

Suppose that $\mathcal K$ is a $K_k$ of colour $(j,c)$
with $c\in\mathcal O$. Every pair of arrays in $\mathcal K$
splits in column $j$, so their $j$th columns are pairwise distinct.
For $0\le t\le H$, let $\mathcal P_t$ be the partition of
$\mathcal K$ by agreement in the first $t$ rows.

A class $v\in\mathcal P_t$ is always considered at level $t$.
In particular, identical subsets at different levels count as
distinct occurrences, and subscripts $v$ include the level.
Put $n_v=|v|$. For $t<H$, the subclasses of $v$ are the
classes of $\mathcal P_{t+1}$ contained in $v$.
Denote their number by $d_v$.
Fix $i\in[H]$ and $v\in\mathcal P_{i-1}$.
Two arrays in $v$ belong to different subclasses precisely when
they split at $(i,j)$. Thus $\{R_{ij}:R\in v\}$ spans a clique in
$(\A,E_{i,c})$, and by \eqref{eq:G2},
\[
 d_v=|\{R_{ij}:R\in v\}|<q.
\]
For $i<H$ we prove two further bounds.
\begin{enumerate}
\item[(a)] Fewer than $n$ subclasses of $v$ contain at least two arrays.

Otherwise choose $n$ such subclasses, indexed by their entries
$\xi$ at $(i,j)$. Choose two arrays in each, with $j$th columns
$V^\xi,\widetilde V^\xi$. Since the two arrays split at $(i',j)$
for some $i'>i$, \eqref{eq:G2} gives
$V^\xi_{>i}[c]\ne\widetilde V^\xi_{>i}[c]$.
Applying \eqref{eq:G5} to the clique of $n$ indices gives
$\xi<\zeta$ with
\[
 A_i(V^\xi,\zeta)\ne A_i(\widetilde V^\xi,\zeta).
\]
Thus $L_{t_{\xi\zeta}}>0$ and $t=t_{\xi\zeta}>0$.
The chosen arrays with entry $\xi$ agree in row $i$, so their
edges to a fixed array with entry $\zeta$ have the same list
$(\ell_1,\ldots,\ell_J)$ and the same $\alpha$.
Since both edges have colour $(j,c)$, the two distinct vectors
belong to $E_t(\alpha)$ and, for the unique $h$ with $\ell_h=c$,
\[
 \rho_{t,\alpha}(A_i(V^\xi,\zeta))
 =h-1=\rho_{t,\alpha}(A_i(\widetilde V^\xi,\zeta)).
\]
This contradicts the injectivity of $\rho_{t,\alpha}$.

\item[(b)] If $\mathcal S,\mathcal T$ are disjoint families of
subclasses of $v$ with
$\sum_{u\in\mathcal S}n_u\ge z$ and $\sum_{u\in\mathcal T}n_u\ge z$,
then $|\mathcal S||\mathcal T|>n^2/4$.

Otherwise choose $z$ arrays from each of $\bigcup\mathcal S$ and
$\bigcup\mathcal T$. Their $j$th columns are distinct and agree
above row $i$. The corresponding sets $S,T$ of vectors $V_{\ge i}$
therefore satisfy
\[
 |S|=|T|=z,\qquad S_1\cap T_1=\varnothing,\qquad
 |S_1||T_1|\le|\mathcal S||\mathcal T|\le n^2/4.
\]
Within $v$, the entry at $(i,j)$ determines the entire $i$th row.
Thus for $(\xi,\zeta)\in S_1\times T_1$ we may define
$\alpha(\xi,\zeta)_{b'}$ by the right side of \eqref{eq:array-C-rule}
when $C_{b'}(\xi)\ne C_{b'}(\zeta)$, and set it equal to $1$
otherwise. By \eqref{eq:G7} some edge between the two sets of
arrays satisfies \eqref{eq:array-C-rule}, contradicting its
colour $(j,c)$.
\end{enumerate}

We prove by descending induction on $t$ that
\[
 n_v<q+(H+1-t)z
 \qquad(0\le t<H,\ v\in\mathcal P_t).
\]
For $t=H-1$ we have $n_v=d_v<q$. Let $t\le H-2$.
If some subclass $u$ of $v$ has $n_u\ge z$, then $n_v-n_u<z$.
Indeed, any $z$ arrays in $v\setminus u$ would belong to at most
$z\le n^2/4$ other subclasses, contradicting~(b) with $\mathcal S=\{u\}$.
The induction hypothesis gives $n_v<n_u+z<q+(H+1-t)z$.

If all subclasses have size less than $z$, the nonsingleton
subclasses together contain fewer than $3z$ arrays. Otherwise
an inclusion-minimal family of nonsingleton subclasses covering at least $z$ arrays covers fewer than
$2z$, leaving at least $z$ in the other nonsingleton subclasses.
By~(a) the two families have fewer than $n$ members in total, so
the product of their sizes is less than $n^2/4$, contrary to~(b).
Thus $n_v<d_v+3z<q+(H+1-t)z$.
Taking $t=0$ gives $k<q+(H+1)z$, contradicting \eqref{eq:G1}.

To handle the remaining colours, choose all values of $F^P_{b'}$
and $F^C_{b'}$ independently and uniformly in their respective ranges.
In a clique of colour $(\mathrm P,i,b')$ or $(\mathrm C,i,b')$,
every pair of arrays splits in row $i$. If the split is at $(i,j)$,
the corresponding words $W^P_{b'}$ or $W^C_{b'}$ first differ at $j$
by the proper colouring $P_{b'}$ or \eqref{eq:array-C-rule},
respectively. Thus the first $t$ entries of row $i$ and the first
$t$ coordinates of the words induce the same partition $\mathcal P_t$
for $0\le t\le s$.

Index the $N$ arrays of such a clique by $[N]$ in lexicographic
order of their $i$th rows.
As in the proof of Claim~\ref{clm:deletion-words}, the first differing coordinates of
consecutive rows determine the partitions of $[N]$, giving at most
$s^{N-1}$ choices for $(\mathcal P_0,\ldots,\mathcal P_s)$.
With $n_v,d_v$ as before, sum over $v\in\mathcal P_t$ for
$0\le t<s$, counting each class once for each $t$ at which it occurs.
Since $\sum_{v\in\mathcal P_t}n_v=N$ and
$\sum_{v\in\mathcal P_t}d_v=|\mathcal P_{t+1}|$, we have
\begin{equation}\label{eq:G9}
 \sum_v n_v=sN,\qquad
 \sum_v(d_v-1)=N-1,\qquad
 \sum_{v:\,d_v\ge2}d_v\le2(N-1).
\end{equation}
Each pair of arrays separates into distinct subclasses
at exactly one step. We count possible tuples of distinct words
and required function values, then take a union bound over the
tuples. For $N$ fixed distinct words, any prescribed values
on all $\binom N2$ pairs occur with probability $X^{-\binom N2}$
for $F^P_{b'}$ and $Y^{-\binom N2}$ for $F^C_{b'}$.

Suppose first that a $K_k$ has colour $(\mathrm P,i,b')$.
For $v\in\mathcal P_{j-1}$ the subclasses are ordered by their
distinct entries at $(i,j)$. These entries form a clique in
$G_{b'}$, so $d_v<D$. Fix $R\in v$ with $R_{ij}=\xi$ and
$j$th column $V$. For every $R'$ in a given later subclass
with entry $\zeta>\xi$, the colouring rule requires
\[
 F^P_{b'}(\{W^P_{b'}(R),W^P_{b'}(R')\})
 =f_{t_{\xi\zeta}}(A_i(V,\zeta))_h,
\]
where $h$ is the position of $b'$ in the increasing list of
$T_{\xi\zeta}$. The right side is constant as $R'$ varies
within that subclass. Thus one $P_{b'}$-image per subclass and
at most $d_v-1$ function values per array suffice at $v$.
Since $X^{d_v-1}\le X^{D-1}\le M_P$ and $d_v\le n_v$,
\[
 M_P^{d_v}X^{n_v(d_v-1)}
 \le M_P^{n_v}X^{d_v(d_v-1)}
 \le M_P^{n_v}X^{D(d_v-1)}.
\]
By \eqref{eq:G9} there are at most $M_P^{sk}X^{D(k-1)}$ choices
of words and function values per sequence of partitions.
The union bound over at most $s^{k-1}$ sequences and $r$ colours
gives the probability bound $\delta_P$ in \eqref{eq:G11}.

Now suppose that a $K_k$ has colour $(\mathrm C,i,b')$.
Put $m_v=n_v/\kappa$ and let $t_0$ be the largest $t$ for which
some $v\in\mathcal P_t$ satisfies $m_v\ge s-t+0.01s$.
Such a $t_0$ exists and is less than $s$ since
$k/\kappa=s/0.99\ge1.01s$ and $1/\kappa<0.01s$.
Fix such a class $v_0\in\mathcal P_{t_0}$ and put
\[
 \mu=m_{v_0}\in[0.01s,s/0.99],\qquad N=n_{v_0}=\kappa\mu\ge0.0099k.
\]
For $t_0\le t\le s$, restrict $\mathcal P_t$ to $v_0$.
At level $t_0$ we have $m_{v_0}=\mu$. At every level $t>t_0$,
maximality of $t_0$ gives $m_v<s-t+0.01s\le\mu-(t-t_0)$.
Thus, for $t_0\le t\le s$,
\[
 m_v\le L_v=\mu-(t-t_0)\qquad(v\in\mathcal P_t).
\]
For $v\in\mathcal P_t$ with $t_0\le t<s$, write
$m_1\ge\cdots\ge m_{d_v}$ for the sizes of its subclasses
divided by $\kappa$, and put
\[
 B_v=\min\left\{m_v,\ m_v^2-\sum_{j=1}^{d_v}m_j^2\right\}.
\]
If $d_v\ge2$, specify the $C_{b'}$- and $D_{b'}$-images of the
entry at $(i,t+1)$ for each subclass. By \eqref{eq:array-C-rule},
the values of $F^C_{b'}$ on pairs from different subclasses are
then determined by the $n_v$ images
$Q_{b'}((R_{\ell,t+1})_{\ell=i+1}^H)$, $R\in v$.
There are $\kappa^2(m_v^2-\sum_j m_j^2)/2$ such pairs.
Thus, given the two images per subclass, the logarithm of the
number of assignments of function values is at most
\[
 \min\left\{n_v\log M_Q,\,
 \frac{y\kappa^2}{2}\left(m_v^2-\sum_jm_j^2\right)\right\}
 \le y\kappa^2 d B_v
 \le y\kappa^2\bigl(cm_v+(d-c)B_v\bigr),
\]
since $d\ge1/2$ and $B_v\le m_v$. If $d_v=1$, there are no
crossing pairs. We record only the common $C_{b'}$-image, at
cost $\log M_C\le c\kappa y\le y\kappa^2cm_v$ since $n_v\ge1$.

Summing over these classes for $t_0\le t<s$ gives
$\sum_v m_v=\mu(s-t_0)\le\mu^2$. We next prove
\begin{equation}\label{eq:potential-sum}
 \sum_v B_v\le\mu^2/2+2\mu\log(4\mu).
\end{equation}
For $0\le u\le L$ put
\[
 A(u,L)=2\int_0^u\min\{x,L-x\}\,dx
 =u^2-\tfrac12\max\{2u-L,0\}^2.
\]
The function $A$ is nondecreasing in $L$ and superadditive in $u$.
Indeed, for $0\le h\le L$, the difference $A(u+h,L)-A(u,L)$
is concave in $u$ on $[0,L-h]$ and equals $A(h,L)$ at both
endpoints by symmetry.

Put $L=L_v$ and $\delta=m_v-m_1$. If $\delta\le1/2$, then
$2m_v-L\le2m_1-(L-1)$, so
\[
 A(m_v,L)-\sum_j A(m_j,L-1)
 \ge m_v^2-\sum_jm_j^2\ge B_v.
\]
If $\delta>1/2$, then $m_1\le L-1$ and superadditivity gives
\[
\begin{aligned}
 A(m_v,L)
 &\ge A(m_1+1/2,L)+A(\delta-1/2,L)\\
 &\ge A(m_1,L-1)+m_1+1/4+A(\delta,L)-\delta\\
 &\ge\sum_j A(m_j,L-1)+B_v-2\delta,
\end{aligned}
\]
using $A(m_1+1/2,L)=A(m_1,L-1)+m_1+1/4$,
$\partial A/\partial u\le2u$,
$A(\delta,L)\ge\sum_{j\ge2}A(m_j,L-1)$ and $B_v\le m_v$.

Since $L_u=L_v-1$ for each subclass $u$ of $v$, the $A$ terms
telescope to at most $A(\mu,\mu)=\mu^2/2$. For $\delta>1/2$,
each array of $v$ outside a chosen largest subclass contributes
$1/\kappa$ to $\delta$ and lies in a subclass of size at most $n_v/2$.
This occurs at most $1+\log(2\mu)$ times per array, since $m_v$
starts at $\mu$, never increases and exceeds $1/2$ before each
such decrease. Thus the terms $2\delta$ contribute at most
$2(N/\kappa)\log(4\mu)$, proving \eqref{eq:potential-sum}.

For fixed $N,t_0$, ordering $v_0$ by the $i$th rows gives at most
$s^{N-1}$ sequences of partitions of $[N]$ and $M_C^{t_0}$ choices
for the common first $t_0$ coordinates of the words.
By \eqref{eq:G9} at most $2(N-1)$ subclasses require both
$C_{b'}$- and $D_{b'}$-images. Together with the common prefix,
the recorded $C_{b'}$-images determine all $N$ words.
The assignments counted at the splitting steps specify the
required values of $F^C_{b'}$ on all $\binom N2$ pairs.
By \eqref{eq:potential-sum} and the union bound, the logarithm of
the probability that such a class exists for a fixed colour and
fixed $N,t_0$ is at most
\[
 N\log s+sc\kappa y+2N(c\kappa y+\log M_D)
 +y\kappa^2\left(\tfrac{c+d}2\mu^2+2(d-c)\mu\log(4\mu)\right)
 -y\binom N2.
\]
Dividing by $yN^2$ gives at most $-(1-c-d)/2$ plus an error
bounded by
\[
 \frac1\mu\left(2\log(4\mu)+1+\frac{2\log M_D}{\kappa y}
                  +\frac{\log s+51}{\kappa}\right)
 \le\frac{300}{s}\left(\log s+1+\frac{\log M_D}{Ky}\right),
\]
since $c\le1/2$, $cs/\mu\le50$, $\kappa\ge69$, $0.01s\le\mu\le s/0.99$ and $s\ge1024$.
By \eqref{eq:G10a} the probability is at most $2^{-\beta yN^2}$.
Summing over at most $rks$ choices of colour, $N$ and $t_0$, and
using $N\ge0.0099k$, gives the bound $\delta_C$ in \eqref{eq:G10}.

Since $\delta_C+\delta_P<1$, some choice of the functions gives
an $r$-colouring with no monochromatic $K_k$.
The words $W^P_{b'}(R)$ and $W^C_{b'}(R)$
give proper vertex colourings for $(\mathrm P,i,b')$ and
$(\mathrm C,i,b')$, respectively. For colour $(j,c)$, assign to
$R$ the vector $V[c]$ of its $j$th column $V$ if $c\in\mathcal O$,
and the entry $R_{ij}$ if $c\in\mathcal B_i$.
These colourings are proper by \eqref{eq:G2} and the splitting rule.
\end{proof}
We now choose the parameters in Lemma~\ref{lem:array-construction}
to establish Proposition~\ref{array}.

\begin{proof}[Proof of Proposition~\ref{array}]
We prove both assertions simultaneously for all admissible $k$
by strong induction on $r$.
Write $L=\log r$. In Lemma~\ref{lem:array-construction} take
\[
\begin{gathered}
 b=L/80,\quad h=0.01251L/H,\\
 X=\ceil{2^{x_0}},\quad Y=\ceil{2^{y_0}},\quad g=0.499x_0,\quad
 n=\ceil{2^{-j_0}k},\quad z=\ceil{Zk},\\
 q=\ceil{\omega k},\qquad \omega=0.9999-(H+1)Z.
\end{gathered}
\]
The remaining parameters are given below, with $H=8$ for
$96<L\le160$ and $H=12$ for $160<L\le204$.
\begingroup
\setlength{\arraycolsep}{4pt}
\[
\begin{array}{c|c|ccccc}
 L&H&S&y_0&j_0&x_0&K_0\\ \hline
 {[39.98,50]}&3&0.70L-7.52&S-11.25&y_0/2+8&4&180\\
 (50,60]&4&0.70L-8&S-13.5&y_0/2+10&5&256\\
 (60,96]&5&0.70L-9&S-17&y_0/2+12&L/6-4&512\\
 (96,204]&8,12&0.75L-10&S-22&0.375L+1&(5L/8-34)/3&1024\\
 (204,\infty)&6&0.45L+\log 0.46&0.35L&0.25L&0.125L&r^{0.30}
\end{array}
\]
\[
\begin{array}{c|cccc}
 H&Z&\phi&P&T_w\\ \hline
 3&0.025&2.25h&0.1145&2.7h(2w-1)/y_0\\
 4&0.0125&2.15h&0.0815&2.4h(2w-1)/y_0\\
 5&0.01&2.16h&2.30h/x_0&3.35wh/y_0\\
 8,12&0.001&2.04h&2.08h/x_0&(1.35+2.82w)h/y_0\\
 6&0.002&0.46&0.0338&0.00628f_w
\end{array}
\]
\endgroup
Here $f_w=t_w(1+2(w-1)/(t_w-1))$, with $t_w=3$ for $w\le4$
and $t_w=4$ otherwise. For $L>204$ put $r'=\ceil{r^{0.375}}$
and $B=\ceil{r^{0.175}}$. Set
\[
 (m,s,c',\gamma)=
 \begin{cases}
 (\floor{\phi r/2^S},\floor{2^S},2,1.5),&L\le204,\\
 (r'B,\floor{\phi r/(r'B)},1.12,7),&L>204.
 \end{cases}
\]
With $K=k/s$ and $w=H-i+1$ for $i<H$, put
\[
 a=\ceil{brK/H},\qquad p=\ceil{Pr},\qquad p_i=\ceil{T_wr}.
\]
For $L>204$, monotonicity of $L2^{-\alpha L}$ for $\alpha\ge0.05$ gives
\begin{equation}\label{eq:F1}
 \begin{gathered}
 Lr^{-0.05}<0.18,\qquad Lr^{-0.075}<0.007,\\
 Lr^{-0.10}<1/6100,\qquad Lr^{-0.15}<2\cdot10^{-7}.
 \end{gathered}
\end{equation}

Since $r^{0.55}\le r'B\le1.00001r^{0.55}$ for $L>204$,
$0.9999\cdot2^S\le s\le2^S$ in all cases. By the hypotheses of Proposition~\ref{array},
\[
 \log k\ge\ell=
 \begin{cases}
 0.70L-0.01,&H=3,\\
 0.70L,&H=4,5,\\
 0.75L,&H=6,8,12,
 \end{cases}
 \qquad K\ge2^{\ell-S}\ge K_0\ge180.
\]
Thus $Hsa\ge brk$, and $a\le hrK$ since $(h-b/H)rK>1$.
From $\ell-2j_0\ge-2$, $\ell-j_0>15$ and $j_0>12$ we obtain
\[
 2\le n\le1.001\cdot2^{-j_0}k<z,\quad
 z<k/16\le n^2/4,\quad q+(H+1)z\le0.9999k+14<k.
\]

Since $sm\le\phi r$,
\[
 \frac{sm+(H-1)p+\sum_{i<H}p_i}{r}
 \le\phi+(H-1)P+\sum_{w=2}^H T_w+2(H-1)/r.
\]
For fixed $H$ the sum of the first three terms is convex in $L$,
since each nonlinear term is a positive multiple of
$L/(\alpha L-\delta)$ with $\alpha L>\delta>0$. At the endpoints
the sum is below $0.997,0.999,0.997,0.984,0.998$ for
$H=3,4,5,8,12$, respectively. For $H=6$ it equals
$0.46+5\cdot0.0338+59\cdot0.00628<0.9996$ since $\sum_{w=2}^6 f_w=59$.
As $2(H-1)/r<0.0001$, this proves \eqref{eq:G1}.

For $L\le204$ take $m'=m-H$, $\mathcal O=[m']$ and
$\mathcal B_i=\{m'+i\}$. Since $\phi>0.28$ and $L-S>19.5$,
$m'\ge0.9999\phi 2^{L-S}$. For $H=3$ we have $J=89$ and
$\phi>0.37$, and for $H=4$ we have $J=222$ and $L-S\ge23$.
For $H=5,8,12$, $6\le x_0\le32$ and $X\le1.016\cdot2^{x_0}$
give $XJ\le1.5x_0\,2^{2x_0}$, and $L-S-x_0\ge21$.
Thus $J/m'<1/3000$ in each case. As $q>2^{16}$ and $\omega\phi/h>2.013$,
\[
 \frac4q+\frac J{m'}\log\frac{em'}J<0.005,\qquad
 0.995qm'\ge0.995\cdot0.9999^2\cdot2.013hrK>2a.
\]
Thus \eqref{eq:P2} holds with $m'$ layers on $\A$.
In row $i$ assign $m'+i$ to each $\{\xi,\zeta\}$ lying in fewer
than $J$ layers of Lemma~\ref{layer}. Otherwise list the first $J$
layers containing $\{\xi,\zeta\}$ in increasing order of index.
The lemma excludes $K_q$ in $(\A,E_{i,m'+i})$, and for $c\in\mathcal O$
the graph $(\A,E_{i,c})$ inherits a proper colouring from layer $c$.
This proves \eqref{eq:G2} with $w_*=0.501k$.

For $L>204$, $2^{76}<r'<r$ and $q\ge0.9859k\ge r'$.
Thus $(r',q)$ satisfies Proposition~\ref{array}(i) if $\log r'\le96$
and (ii) otherwise, including the hypotheses for the chromatic bound.
Since $\log r'\ge0.375L$, the induction hypothesis gives a
colouring on at least $2^{0.375br'q}$ vertices. Restricting it
to a subset of the required size gives
$\chi:\pairs{[N]}\to[r']$, $N=2^{\floor{0.375br'q}}$,
with no monochromatic $K_q$ and a proper vertex colouring
$\psi_c:[N]\to[2^{w_*}]$ of the graph of each colour $c$, where
$w_*=q(r')^{0.45}$. By $\ln X<0.088L$ and \eqref{eq:F1},
$J\le0.099r^{0.125}L<0.018B$.
Since $m=r'B$ and $0.375br'q>2000$,
\[
 (B-J)\log N-B
 \ge 0.982\cdot0.375bqm-2B
 \ge 0.981\cdot0.375bqm
 > brK/H,
\]
where the last inequality follows from $q\ge0.9859k$,
$sm>0.4599r$ and $0.981\cdot0.375\cdot0.9859\cdot0.4599H>1$.
Since $\log N$ is an integer, $(B-J)\log N-B\ge a$.

By \eqref{eq:gilbert} and $\sum_{l=0}^{J-1}\binom Bl(N-1)^l\le2^BN^J$,
there are at least $2^{-B}N^{B-J}\ge2^a$ vectors in $[N]^B$ at
pairwise Hamming distance at least $J$. Index $2^a$ of them by
$\xi\in\A$, writing $(\xi_1,\ldots,\xi_B)$ for the vector indexed by
$\xi$. Take
$\mathcal O=[B]\times[r']$ and $\mathcal B_i=\varnothing$.
In every row assign to $\{\xi,\zeta\}$ the list of
$(e,\chi(\{\xi_e,\zeta_e\}))$ for the first $J$ coordinates $e$
with $\xi_e\ne\zeta_e$, in increasing order of $e$.
Projection onto coordinate $e$ maps every clique in
$(\A,E_{i,(e,c)})$ injectively to a clique of colour $c$ under $\chi$,
giving \eqref{eq:G2} with $h_{i,(e,c)}(\xi)=\psi_c(\xi_e)$.

We have $\log Q=\ceil{x_0}$ and $1\le d_0<D\le K$. Put
$U=0.501(2H-1)+0.015$ for $L\le204$ and $U=12(r')^{0.45}$ otherwise.
Since $j_0\ge0.35L-1.385$ for $L\le204$ and $j_0=0.25L$ otherwise,
$(L+5)n/k\le1.001(L+5)2^{-j_0}<0.015$. Thus $(2H-1)w_*+(L+5)n\le Uk$.
Since $W_*\le U\gamma XJkn$, $p\ge Pr$ and $n\ge2^{-j_0}k$,
\eqref{eq:G4} follows from
\begin{equation}\label{eq:F3}
 \frac hP+\frac{4\log Q+6}{K_0}+\frac{0.47g^2}C+1.64g\sqrt E<g,
 \qquad C=\frac{s\,2^{-j_0}}Q,\qquad E=\frac{U\gamma XJQ}P\,2^{j_0-L}.
\end{equation}

For $H=3,4$, replacing $C$ in the third term by
$0.999\cdot2^{S-j_0}/Q$ gives a convex upper bound in $L$,
being affine plus positive multiples of exponentials of affine
functions. By \eqref{eq:log-estimate}, the endpoint values are below
$1.98<1.996=g$ for $H=3$ and $2.43<2.495=g$ for $H=4$.

For $H=5,8,12$, $Q<2^{x_0+1}$ and the bound on $XJ$ give
\[
 C>0.499\cdot2^{S-j_0-x_0},\qquad
 E\le(4.5U/P)x_0\,2^{j_0+3x_0-L}.
\]
Consequently,
\[
\begin{array}{c|ccccc}
 H&S-j_0-x_0&L-j_0-3x_0&P&C&E\\ \hline
 5&\ge7&0.15L+13&\ge0.046&>63&<0.00064\\
 8,12&L/6+1/3&33&>0.009&>2^{15}&<0.000025
\end{array}
\]
using that $x_0r^{-0.15}$ decreases for $H=5$.
For $H=6$, $Q<2^{x_0+1}$ gives $C>0.22r^{0.075}$, and the bound
on $J$ yields $E\le500r^{-0.20625}L<10^{-7}$.
For $H\ge5$ the left side of \eqref{eq:F3} divided by $x_0$ is at most
\[
 \frac h{Px_0}+\frac{4+10/x_0}{K_0}
 +\frac{0.47x_0}{4C}+0.82\sqrt{E}<0.495<0.499,
\]
by substitution, using \eqref{eq:F1} for $H=6$.

For each row $i<H$ take $M_D=2^{\ceil{D_*Ky_0}}$, where
\[
 \begin{array}{c|ccc}
 H&c&d&D_*\\ \hline
 3,4&0.40&0.57&20\\
 5&0.33&0.66&200\\
 8,12&0.25&0.74&200\\
 6&0.999/t_w&0.999(1-1/t_w)&200
 \end{array}
\]
Put $A_w=h/T_w$ and $e_*=(\ell+6)/K_0$. Then
\[
 \frac{a}{p_iK}\le A_w\le y_0/6,\qquad
 \frac{\log k+6}{K}\le e_*<0.03y_0
\]
by the parameter tables and monotonicity of $(\log k+6)/k$.
In particular $\varepsilon_D\le0.2/D_*$. Using
$Y\le1.002\cdot2^{y_0}$, $y\le y_0+0.004$ and the bounds on $s,n,z$,
the left side of \eqref{eq:G8} is at most
\begin{equation}\label{eq:F4}
 \frac{A_w+7/K_0}{0.99cy_0}
 +\frac{2((w-1)A_w+e_*)}{0.99dy_0}
 +\frac{0.4}{D_*}
 +\frac{1.395wA_w}{Z\,2^{S-y_0}}
 +\frac{0.71y_0}{4Z^2\,2^{2j_0-y_0}} .
\end{equation}

For $L\le204$ and fixed $H,w$, $A_w/y_0$, $\ell-y_0$, $S-y_0$
and $2j_0-y_0$ are constant. Thus \eqref{eq:F4} is affine in $y_0$
plus a positive multiple of $1/y_0$, hence convex in $L$. For fixed
$H,L$ it is linear fractional in $w$ with positive denominator.
It therefore suffices to substitute $w=2,H$ at both endpoints of
each interval. Using $2^{11.25}>2300$ and $2^{13.5}>11000$ gives
\[
 \begin{array}{c|ccccc}
 H&3&4&5&8&12\\ \hline
 \text{Upper bound in \eqref{eq:F4}}&0.994&0.980&0.946&0.986&0.990
 \end{array}
\]
For $H=6$, $f_w A_w<0.3326L$, $t_w(1+2/(t_w-1))\le7$,
$e_*<10^{-6}$ and $T_w/w>0.018$. By \eqref{eq:F1},
\eqref{eq:F4} is at most
\[
 \frac{0.3326L+7e_*}{0.98901y_0}+0.002+
 L(177r^{-0.10}+16000r^{-0.15})<1 .
\]
This proves \eqref{eq:G8}.

Since $\log M_D/(Ky)\le D_*+1$, the table gives
\[
 \beta\ge
 \begin{cases}
 0.015-300(20+22)/2^{20},&H=3,4,\\
 0.0005-300(32+202)/2^{32},&H\ge5
 \end{cases}
 >0.0004,
\]
using $s>2^{20}$ and, for $H\ge5$, $s>2^{32}$. Thus
$\log\delta_C<k-0.0004y(0.0099k)^2<-1$ by
$\log(rks)<k$ and $k>2^{27}$. Since $M_P\le2^{gK}$ and $D\le K$,
\[
 \frac{\log\delta_P}{k^2}
 \le g-\frac x2+\frac xs+\frac{L+x/2}{k}+\frac{\log s}{k}
 \le -0.004+2L/s<-0.003,
\]
using $x_0\ge4$, $x,\log s\le L$, $k\ge180s$ and
$s>0.4599r^{0.45}$ for $L>204$.

Thus $\delta_P+\delta_C<1$, and Lemma~\ref{lem:array-construction}
gives the required colouring on $2^{Hsa}\ge r^{rk/80}$ vertices.
For $L\ge76$ and $k\ge r$, the graphs of colours
$(\mathrm C,i,b')$, $(\mathrm P,i,b')$ and $(j,c)$ with
$c\in\mathcal O$ have chromatic number at most
\[
 \max\{M_C^s,M_P^s,2^{Hw_*}\}
 \le 2^{k\max\{L,7r^{0.16875}\}}\le 2^{kr^{0.45}},
\]
since $M_C^s,M_P^s\le 2^{kL}$ and $Hw_*\le7kr^{0.16875}$.
Colours $(j,c)$ with
$c\in\mathcal B_i$ occur only for $L\le204$. Their graphs have
chromatic number at most $2^a$, where
$a\le hrK\le0.252\cdot2^{10}kr^{0.30}<kr^{0.45}$ since
$h\le0.252$ and $s\ge2^{-10}r^{0.70}$ for $76\le L\le204$.
This completes the induction.
\end{proof}
\noindent\textbf{AI statement.}
The authors used OpenAI's Codex to assist with the development
of the proofs, the verification of numerical estimates, and
the writing and revision of the manuscript. The authors have
reviewed all mathematical arguments and take
full responsibility for the content of this paper.

\pdfbookmark[1]{\refname}{sources}

\end{document}